\documentclass{article}
\usepackage{textcomp}
\usepackage[preprint]{tmlr}

\usepackage{amsmath,amsfonts,bm}

\def\eqref#1{equation~\ref{#1}}
\def\1{\bm{1}}

\DeclareMathAlphabet{\mathsfit}{\encodingdefault}{\sfdefault}{m}{sl}
\SetMathAlphabet{\mathsfit}{bold}{\encodingdefault}{\sfdefault}{bx}{n}

\newcommand{\R}{\mathbb{R}}

\makeatletter
\renewcommand{\eqref}[1]{\textup{\tagform@{\ref{#1}}}}
\makeatother

\usepackage{amsmath}
\usepackage{amssymb}
\usepackage{amsthm}
\usepackage{bm}

\usepackage{graphicx}
\graphicspath{{paper_assets/figures/}{figures/}}
\usepackage{booktabs}

\usepackage{hyperref}
\usepackage{url}

\title{
Consistency-Preserving Selectivity in Mamba State Space Models
}

\author{
    \name Haojie Liu
    \email hliu332@ucr.edu \\
    \addr Department of Economics \\
    University of California, Riverside
    \AND
    \name Zihan Lin \\
    \email zlin169@ucr.edu
    \addr Department of Economics \\
    University of California, Riverside
}

\newtheorem{theorem}{Theorem}
\newtheorem{lemma}[theorem]{Lemma}
\newtheorem{proposition}[theorem]{Proposition}
\newtheorem{corollary}[theorem]{Corollary}

\theoremstyle{definition}

\newtheorem{assumption}[theorem]{Assumption}

\theoremstyle{remark}

\newcommand{\CPSD}{\textsc{CPSD}}
\newcommand{\CPSMamba}{\textsc{CPS-Mamba}}

\newcommand{\dd}{\,\mathrm{d}}
\newcommand{\norm}[1]{\left\lVert #1 \right\rVert}
\providecommand{\R}{\mathbb{R}}

\newcommand\blfootnote[1]{%
  \begingroup
  \renewcommand\thefootnote{}%
  \footnote{#1}%
  \addtocounter{footnote}{-1}%
  \endgroup
}
\def\month{MM}
\def\year{YYYY}
\def\openreview{\url{https://openreview.net/forum?id=XXXX}}

\begin{document}

\maketitle
\blfootnote{We used ChatGPT for language editing. The authors verified all content.}
\begin{abstract}
Selective state space models couple continuous-time dynamics with data-dependent discretization. We show that, for a one-gate two-endpoint selective recurrence, a uniform cubic local defect holds if and only if the endpoint weight remains within \(O(\Delta)\) of the midpoint, implying a sharp \(O(\Delta)\) consistency--selectivity barrier. We introduce Consistency-Preserving Selective Discretization and CPS-Mamba, whose shared gate attains this maximal selectivity scale while preserving global second-order convergence. The same scalar-gated family cannot achieve uniform local error \(O(\Delta^4)\) over a sufficiently rich forcing class. Numerical tests recover the predicted convergence orders and the law \(p(\alpha)=\min\{2,1+\alpha\}\). In controlled language-modeling experiments with approximately 78M parameters and 100M training tokens, CPS-Mamba remains at practical parity with Mamba-3 and outperforms the nonselective fixed-midpoint baseline in all three seeds.
\end{abstract}

\section{Introduction}
\label{sec:introduction}

State space models (SSMs) connect continuous-time linear dynamics to discrete
sequence models. Structured constructions such as S4 showed that carefully
parameterized linear state dynamics can process long sequences efficiently
\citep{gu2022s4}. Mamba introduced input-dependent \emph{selectivity}
\citep{gu2023mamba}, Mamba-2 related these recurrences to structured
semiseparable matrices \citep{dao2024mamba2}, and Mamba-3 returned to the
continuous-time viewpoint with an exponential-trapezoidal recurrence
\citep{lahoti2026mamba3}. In this setting, the discretization is part of the
architecture.

Consider
\begin{equation}
    \dot{\bm h}(t)=A(t)\bm h(t)+\bm f(t).
    \label{eq:intro_ltv}
\end{equation}
Mamba-3 forms the transition from the right-endpoint generator $A_n$ and
approximates the forcing integral by a data-dependent mixture of the two
endpoints. The forcing term is second-order when
$\lambda_n=\tfrac12+O(\Delta_n)$, but the default parameterization leaves
$\lambda_n$ unconstrained \citep{lahoti2026mamba3}. The right-endpoint
transition still incurs a generic $O(\Delta_n^2)$ local defect when $A(t)$
varies in time. Second-order forcing quadrature therefore does not imply
second-order consistency of the full selective recurrence.

A fixed midpoint rule removes the leading endpoint asymmetry, but also
removes data-dependent endpoint selection. The question is how much
endpoint selectivity a two-endpoint selective SSM can retain while remaining
uniformly second-order consistent with its continuous-time dynamics.

We study a one-gate, two-endpoint family in which the same scalar $w_n$
interpolates the generator and mixes the forcing endpoints. Its leading local
defect is
\begin{equation}
    \Psi_n(\bm h(t))-\bm h(t+\Delta_n)
    =
    \Delta_n^2\Bigl(w_n-\tfrac12\Bigr)\bm G(t)+O(\Delta_n^3),
    \label{eq:intro_leading_defect}
\end{equation}
with
$\bm G(t)=A'(t)\bm h(t)+\bm f'(t)-A(t)\bm f(t)$.
Over a sufficiently rich class, uniform local error $O(\Delta^3)$ holds if
and only if
$\sup_u\bigl|w(\Delta,u)-\tfrac12\bigr|=O(\Delta)$,
which forces the consistency--selectivity barrier
$\operatorname{diam}_u w(\Delta,u)=O(\Delta)$.
The $O(\Delta)$ scale is sharp, and no scalar-gated two-endpoint rule in this
family can achieve uniform local error $O(\Delta^4)$ over a rich forcing class.

\emph{Consistency-Preserving Selective Discretization} (\CPSD) uses the shared
gate
\begin{equation}
    w_n
    =
    \tfrac12+\tfrac12\tanh(\kappa\Delta_n)\tanh(u_n).
    \label{eq:intro_gate}
\end{equation}
Its selectable range is $\tanh(\kappa\Delta_n)=\kappa\Delta_n+O(\Delta_n^3)$,
so it attains the largest selectivity scale permitted by the barrier while
preserving second-order consistency. Instantiated in Mamba-3, the same
construction is \emph{Consistency-Preserving Selective Mamba} (\CPSMamba):
the generator is interpolated between adjacent endpoints before
exponentiation, and the same gate mixes the forcing.

Under cellwise smooth coefficients, \CPSD\ is globally second-order on
nonuniform meshes, with error controlled by $\Delta_{\max}$. A stable
propagator bound extends the result to long horizons. Unresolved within-cell
jumps remain an information barrier for any endpoint rule.

Manufactured numerical tests recover first-order behavior for the
right-endpoint selective baselines and second-order behavior for both fixed
midpoint and \CPSMamba, including the empirical law
$p(\alpha)=\min\{2,1+\alpha\}$. In a controlled three-seed language-modeling
experiment with approximately $78$M parameters and $100$M training tokens,
\CPSMamba\ remains at practical parity with Mamba-3 and outperforms the
nonselective fixed midpoint in every seed.

\paragraph{Contributions.}
(i)~A full-recurrence leading-defect expansion for a selective two-endpoint
SSM update, including the transition term omitted by a forcing-only analysis.
(ii)~An if-and-only-if consistency envelope, the induced
$O(\Delta)$ selectivity barrier, and an order barrier for the one-gate
two-endpoint family.
(iii)~\CPSD\ and \CPSMamba, whose shared gate attains this scale.
(iv)~Numerical verification of the predicted orders and barrier law, together
with a controlled language-modeling comparison.

\section{Related Work}
\label{sec:related_work}

\subsection{Selective State Space Models}
\label{subsec:related_ssms}

S4 combined structured state matrices with efficient long-sequence
computation \citep{gu2022s4}. S5 simplified the construction using a MIMO
layer and parallel scans \citep{smith2023s5}. Mamba made the state parameters
input-dependent \citep{gu2023mamba}, and Mamba-2 connected the resulting
recurrences to semiseparable matrices \citep{dao2024mamba2}.
\citet{cirone2024theoretical} study what selectivity allows a model to
represent. We ask a complementary question: how endpoint selectivity is
constrained when the discrete recurrence must remain consistent with a
time-varying continuous system.

Mamba-3 is the closest architectural precursor \citep{lahoti2026mamba3}. It
pairs a right-endpoint exponential transition with a learned mixture of the
two forcing endpoints, and identifies
$\lambda_n=\tfrac12+O(\Delta_n)$ as sufficient for second-order forcing
accuracy. Our analysis starts from the complete one-step map. For
time-varying generators, the right-endpoint transition contributes an
additional leading term $\tfrac12\Delta_n^2 A'(t)\bm h(t)$ that remains after
the forcing weight is centered.

\subsection{Numerical Integration of Time-Varying Linear Systems}
\label{subsec:related_numerical}

Exponential integrators and Magnus methods construct high-order
approximations to time-ordered propagators, using midpoint evaluations,
multiple stages, commutators, or additional samples
\citep{blanes2009magnus,suli2003numerical}. Evaluating a time-varying
generator away from a single endpoint is therefore classical. The present
restriction is architectural: two adjacent endpoints and one scalar
data-dependent gate. Theorem~\ref{thm:third_order_barrier} does not
contradict higher-order classical methods, which enlarge the information
set.

\subsection{Closest Concurrent SSM Work}
\label{subsec:related_second_order_ssm}

TIDES treats learned time steps as distinct from physical sampling intervals
and moves input dependence into the state matrix for irregularly sampled
series \citep{soydan2026tides}. We do not restore a physical interpretation
of the learned time variable; we take the continuous system and its
resolution as given and ask which endpoint-selective discretizations converge
at second order. Vision Non-Causal Trapezoidal Mamba uses a trapezoidal
state-space construction to remove directional scanning in vision models
\citep{ramachandran2026vnct}. That objective is spatial aggregation, not the
causal time-varying recurrence and its selector scaling law.

Classical numerical integration does not study learned endpoint selectivity,
and existing selective-SSM work does not characterize full-recurrence
consistency. The present paper connects the two.

\section{Background and Problem Setup}
\label{sec:setup}

\subsection{Continuous and Mamba-3 Dynamics}
\label{subsec:continuous_to_discrete}

We consider
\begin{equation}
    \dot{\bm h}(t)=A(t)\bm h(t)+\bm f(t),\qquad t\in[0,T],
    \label{eq:continuous_system}
\end{equation}
with $\bm h(t)\in\R^d$, $A(t)\in\R^{d\times d}$, and $\bm f(t)\in\R^d$.
In a selective SSM both $A$ and $\bm f$ may depend on the observed sequence.
Let $0=t_0<\cdots<t_N=T$, $\Delta_n=t_n-t_{n-1}$,
$\Delta_{\max}=\max_n\Delta_n$, and write $A_n=A(t_n)$, $\bm f_n=\bm f(t_n)$.
Grids may be nonuniform unless stated otherwise.

If $A$ is constant on $[t_{n-1},t_n]$, variation of constants gives
\begin{equation}
    \bm h(t_n)
    =
    e^{\Delta_n A}\bm h(t_{n-1})
    +\int_{t_{n-1}}^{t_n}e^{(t_n-s)A}\bm f(s)\,\dd s.
    \label{eq:voc_constant_A}
\end{equation}
For time-varying $A$, the exact update uses a propagator $\Phi(t,s)$:
\begin{equation}
    \bm h(t_n)
    =
    \Phi(t_n,t_{n-1})\bm h(t_{n-1})
    +\int_{t_{n-1}}^{t_n}\Phi(t_n,s)\bm f(s)\,\dd s.
    \label{eq:voc_ltv}
\end{equation}
A discrete recurrence therefore approximates both the transition and the
forcing integral.

Mamba-3 uses \citep{lahoti2026mamba3}
\begin{equation}
    \bm h_n
    =
    e^{\Delta_n A_n}\bm h_{n-1}
    +(1-\lambda_n)\Delta_n e^{\Delta_n A_n}\bm f_{n-1}
    +\lambda_n\Delta_n\bm f_n,
    \label{eq:mamba3_recurrence}
\end{equation}
with a learned endpoint weight $\lambda_n$. The transition uses the right
endpoint $A_n$; the forcing uses both endpoints. The scale
$\lambda_n=\tfrac12+O(\Delta_n)$ is sufficient for second-order forcing
accuracy \citep{lahoti2026mamba3}, but the complete one-step map also
inherits the right-endpoint transition error.

\subsection{Shared-Gate Two-Endpoint Family}
\label{subsec:generic_family}

Let $w_n=w(\Delta_n,u_n)\in[0,1]$ with unconstrained selector $u_n$, and
define
\begin{equation}
    A_n^w=(1-w_n)A_{n-1}+w_n A_n,
    \qquad
    E_n^w=\exp(\Delta_n A_n^w).
    \label{eq:Aw_definition}
\end{equation}
The shared-gate recurrence is
\begin{equation}
    \bm h_n
    =
    E_n^w\bm h_{n-1}
    +\Delta_n\bigl[(1-w_n)E_n^w\bm f_{n-1}+w_n\bm f_n\bigr].
    \label{eq:generic_shared_gate}
\end{equation}
We write $\Psi_n^w$ for the corresponding one-step map. The family contains
the fixed midpoint $w_n=\tfrac12$ and strongly selective endpoint rules. A
single scalar gate is the minimal family that can modify both parts of the
recurrence.

\subsection{Consistency and Selectivity}
\label{subsec:consistency_definitions}

If $\bm h(t)$ solves \eqref{eq:continuous_system}, the local defect is
\begin{equation}
    \bm\tau_n=\Psi_n^w\bigl(\bm h(t_{n-1})\bigr)-\bm h(t_n).
    \label{eq:local_defect_definition}
\end{equation}
The method has local order $p+1$ on a class if
$\norm{\bm\tau_n}\le C\Delta_n^{p+1}$ uniformly. Under standard one-step
stability this yields global error $O(\Delta_{\max}^p)$. We call a scheme
\emph{second-order consistent} when the local defect is uniformly
$O(\Delta_n^3)$ and
\begin{equation}
    \max_{0\le n\le N}\norm{\bm h_n-\bm h(t_n)}=O(\Delta_{\max}^2).
    \label{eq:global_second_order_definition}
\end{equation}
Isolated cancellations on particular systems do not establish the scheme
order.

Endpoint selectivity is measured by
\begin{equation}
    \mathcal S(\Delta)
    =
    \operatorname{diam}_u w(\Delta,u)
    =
    \sup_{u,v}\bigl|w(\Delta,u)-w(\Delta,v)\bigr|.
    \label{eq:selectivity_diameter}
\end{equation}
A fixed midpoint has $\mathcal S(\Delta)=0$; an unconstrained sigmoid-type
selector can retain an $O(1)$ range as $\Delta\to0$.

\section{Full Recurrence Consistency}
\label{sec:full_consistency}

\subsection{Regularity}
\label{subsec:regularity}

\begin{assumption}[Cellwise regularity]
\label{assump:cellwise_regularity}
For every interval $[t_{n-1},t_n]$, the maps
$A:[t_{n-1},t_n]\to\R^{d\times d}$ and
$\bm f:[t_{n-1},t_n]\to\R^d$ belong to $W^{2,\infty}$. Values are continuous
across grid points; derivatives may have resolved kinks at cell boundaries.
There exist finite constants $M_0,M_1,M_2,F_0,F_1,F_2$ such that
$\norm{A(t)}\le M_0$, $\norm{A'(t)}\le M_1$, $\norm{A''(t)}\le M_2$,
$\norm{\bm f(t)}\le F_0$, $\norm{\bm f'(t)}\le F_1$, and
$\norm{\bm f''(t)}\le F_2$ almost everywhere on every cell.
\end{assumption}

This includes piecewise smooth paths whose nonsmooth points lie on the grid.
It excludes an unknown jump strictly inside a cell. For the local analysis
we write $t=t_{n-1}$, $\Delta=\Delta_n$, and $w=w_n$.

\subsection{Leading Defect of the Shared-Gate Family}
\label{subsec:shared_gate_defect}

With $A^w=(1-w)A(t)+wA(t+\Delta)$, the one-step map is
\begin{equation}
    \Psi^w(\bm z)
    =
    e^{\Delta A^w}\bm z
    +\Delta\bigl[(1-w)e^{\Delta A^w}\bm f(t)+w\bm f(t+\Delta)\bigr].
    \label{eq:section3_shared_map}
\end{equation}

\begin{theorem}[Full recurrence leading defect]
\label{thm:full_leading_defect}
Suppose Assumption~\ref{assump:cellwise_regularity} holds and $w\in[0,1]$.
Then
\begin{equation}
    \Psi^w(\bm h(t))-\bm h(t+\Delta)
    =
    \Delta^2\Bigl(w-\tfrac12\Bigr)\bm G(t)+\bm R(t,\Delta,w),
    \label{eq:full_leading_defect}
\end{equation}
where
\begin{equation}
    \bm G(t)=A'(t)\bm h(t)+\bm f'(t)-A(t)\bm f(t)
    \label{eq:G_definition}
\end{equation}
and $\norm{\bm R(t,\Delta,w)}\le C_*\Delta^3$ for sufficiently small
$\Delta$. The constant $C_*$ depends on uniform bounds for the coefficients
and the exact state, but not on $w$ or $\Delta$.
\end{theorem}

The three terms in $\bm G(t)$ are temporal variation of the generator, of the
forcing, and their interaction through the state equation. They are not
independent once the full hidden-state update is considered. The proof is
given in Appendix~\ref{app:full_defect_proofs}; the remainder bound is
uniform over $w\in[0,1]$.

\begin{corollary}[Fixed midpoint cancellation]
\label{cor:midpoint_cancellation}
Under Assumption~\ref{assump:cellwise_regularity}, $w=\tfrac12$ yields
$\Psi^{1/2}(\bm h(t))-\bm h(t+\Delta)=O(\Delta^3)$.
\label{eq:midpoint_local_order}
\end{corollary}

If $w=\tfrac12+\varepsilon(\Delta,u)$, then
$\Psi^w(\bm h(t))-\bm h(t+\Delta)=\Delta^2\varepsilon(\Delta,u)\bm G(t)+O(\Delta^3)$.
An $O(\Delta)$ endpoint deviation is compatible with a cubic local defect; an
$O(1)$ deviation generally is not.

\subsection{The Full Defect of Mamba-3}
\label{subsec:mamba3_full_defect}

The Mamba-3 map uses the right-endpoint generator and a forcing weight
$\lambda$ only:
\begin{equation}
    \Psi^{\mathrm{M3}}(\bm z)
    =
    e^{\Delta A(t+\Delta)}\bm z
    +\Delta\bigl[(1-\lambda)e^{\Delta A(t+\Delta)}\bm f(t)+\lambda\bm f(t+\Delta)\bigr].
    \label{eq:mamba3_one_step_map}
\end{equation}

\begin{proposition}[Mamba-3 full recurrence defect]
\label{prop:mamba3_full_defect}
Under Assumption~\ref{assump:cellwise_regularity},
\begin{equation}
    \Psi^{\mathrm{M3}}(\bm h(t))-\bm h(t+\Delta)
    =
    \Delta^2\Bigl[
        \tfrac12 A'(t)\bm h(t)
        +\bigl(\lambda-\tfrac12\bigr)\bigl(\bm f'(t)-A(t)\bm f(t)\bigr)
    \Bigr]
    +O(\Delta^3).
    \label{eq:mamba3_full_defect}
\end{equation}
\end{proposition}

The first term is independent of $\lambda$. If
$\lambda=\tfrac12+O(\Delta)$, the forcing contribution becomes cubic, but the
transition term $\tfrac12\Delta^2 A'(t)\bm h(t)$ remains
(Appendix~\ref{app:proof_mamba3_defect}).

\begin{corollary}[Forcing consistency does not imply full consistency]
\label{cor:forcing_not_full}
If the problem class contains systems with $A'(t)\bm h(t)\neq0$ at a resolved
time, then $\lambda=\tfrac12+O(\Delta)$ is not sufficient for uniform local
error $O(\Delta^3)$ of the complete Mamba-3 recurrence.
\end{corollary}

The homogeneous case $\bm f=0$ already exhibits the transition defect.

\subsection{Three Reference Discretizations}
\label{subsec:reference_discretizations}

Default Mamba-3 uses the right-endpoint transition and an unconstrained
learned forcing weight. Envelope only constrains the forcing weight to
$O(\Delta)$ of one half but leaves the transition unchanged, so
$\tfrac12\Delta^2 A'(t)\bm h(t)$ remains. Fixed midpoint uses $w=\tfrac12$
for both generator and forcing and is second-order with no data-dependent
endpoint selectivity. These three methods isolate the design question
answered in the next section.

\section{The Consistency--Selectivity Barrier}
\label{sec:barrier}

\subsection{Uniform Local Consistency over the Selector}
\label{subsec:uniform_selector_consistency}

Let $\mathcal C$ be a class of systems satisfying
Assumption~\ref{assump:cellwise_regularity}.
For the barrier argument, we first characterize the uniform local
condition. The family \eqref{eq:generic_shared_gate} has a uniformly cubic
local defect over $\mathcal C$ if there exist $C>0$ and $\Delta_0>0$ such that
\begin{equation}
    \sup_u
    \norm{\Psi^{w(\Delta,u)}(\bm h(t))-\bm h(t+\Delta)}
    \le C\Delta^3
    \label{eq:uniform_second_order}
\end{equation}
for every system in $\mathcal C$, every resolved cell, and every
$0<\Delta\le\Delta_0$.

\begin{assumption}[Probe richness]
\label{assump:probe_richness}
The class $\mathcal C$ contains a scalar forcing system
$A(t)=0$, $h(0)=0$, $f(t)=tv$ for some fixed $v\neq0$.
\label{eq:affine_probe}
\end{assumption}

\subsection{A Necessary and Sufficient Consistency Envelope}
\label{subsec:iff_envelope}

\begin{theorem}[Uniform local characterization]
\label{thm:iff_consistency_envelope}
Suppose Assumptions~\ref{assump:cellwise_regularity} and
\ref{assump:probe_richness} hold. For the shared-gate family
\eqref{eq:generic_shared_gate}, the following are equivalent.
\begin{enumerate}
    \item The local defect is uniformly $O(\Delta^3)$ over the class and the
    selector.
    \item There exists $K>0$ such that
    \begin{equation}
        \sup_u\Bigl|w(\Delta,u)-\tfrac12\Bigr|\le K\Delta
        \label{eq:consistency_envelope}
    \end{equation}
    for all sufficiently small $\Delta$.
\end{enumerate}
\end{theorem}

\begin{proof}[Proof sketch]
Sufficiency is Theorem~\ref{thm:full_leading_defect}: an $O(\Delta)$
midpoint deviation makes the leading term $O(\Delta^3)$. Necessity uses the
affine probe. Then $A=0$, $h(\Delta)=\tfrac12\Delta^2 v$, and the numerical
update is $w(\Delta,u)\Delta^2 v$, so the defect is exactly
$\Delta^2\bigl(w(\Delta,u)-\tfrac12\bigr)v$. Uniform cubic error forces
\eqref{eq:consistency_envelope}. The complete argument is
Appendix~\ref{app:proof_iff_envelope}.
\end{proof}

The result is scheme-level. Transfer to a neural parameter manifold requires
that the architecture can locally realize the probe and the relevant selector
values.

\subsection{The Consistency--Selectivity Barrier}
\label{subsec:consistency_selectivity_barrier}

\begin{corollary}[Consistency--selectivity barrier]
\label{cor:consistency_selectivity_barrier}
Under the conditions of Theorem~\ref{thm:iff_consistency_envelope}, every
shared-gate scheme satisfying its uniform cubic local-defect condition obeys
\[
\mathcal S(\Delta)\le 2K\Delta
\]
for all sufficiently small $\Delta$.
\label{eq:selectivity_barrier}
\end{corollary}

The proof is the triangle inequality
$\lvert w(\Delta,u)-w(\Delta,v)\rvert
\le\lvert w-\tfrac12\rvert+\lvert w'-\tfrac12\rvert$
(Appendix~\ref{app:proof_selectivity_barrier}). A gate whose range remains
$O(1)$ as $\Delta\to0$ cannot be uniformly second-order consistent in this
family, but a nonzero $O(\Delta)$ range remains available at every finite
resolution. Diameter $O(\Delta)$ alone is not sufficient: the range could
shrink around a point other than $\tfrac12$. The invariant is the centered
envelope \eqref{eq:consistency_envelope}.

\subsection{A Continuous Order Law}
\label{subsec:continuous_order_law}

If $\sup_u\lvert w(\Delta,u)-\tfrac12\rvert\le K\Delta^\alpha$ for some
$\alpha\ge0$, Theorem~\ref{thm:full_leading_defect} gives
$\norm{\bm\tau_n}=O(\Delta_n^{\min\{3,2+\alpha\}})$ and, under one-step
stability, the global order
\begin{equation}
    p(\alpha)=\min\{2,\,1+\alpha\}.
    \label{eq:barrier_order_law}
\end{equation}
Full second order requires $\alpha\ge1$. The rate is sharp on the affine
probe whenever the selector attains a midpoint deviation of order
$\Delta^\alpha$ (Appendix~\ref{app:order_law_sharpness}).

\subsection{An Order Barrier for the Minimal Family}
\label{subsec:order_barrier}

\begin{theorem}[Order barrier for a scalar-gated two-endpoint rule]
\label{thm:third_order_barrier}
Consider \eqref{eq:generic_shared_gate}. If the problem class contains both
$f_1(t)=tv$ and $f_2(t)=t^2 v$ for some $v\neq0$, then no scalar gate
$w(\Delta,u)$ can yield uniform local error $O(\Delta^4)$ over this class
and all admissible selector values.
\end{theorem}

\begin{proof}[Proof sketch]
The affine probe forces $w=\tfrac12+O(\Delta^2)$ for local $O(\Delta^4)$
error. The quadratic probe forces $w=\tfrac13+O(\Delta)$. These requirements
are incompatible as $\Delta\to0$. Details are in
Appendix~\ref{app:proof_third_order_barrier}.
\end{proof}

Higher-order methods that add stages, samples, or derivative information are
outside the scope of the theorem. Second-order consistency can be recovered
without enlarging the two-endpoint architecture. The centered envelope
\[
\sup_u \left|w(\Delta,u)-\frac12\right|=O(\Delta)
\]
is sufficient for second order. To attain the largest permitted
selectivity scale, the gate must additionally satisfy
\[
\operatorname{diam}_u w(\Delta,u)=\Theta(\Delta).
\]
The CPS gate below satisfies both conditions and therefore preserves
the maximal asymptotic selectivity scale allowed by
Corollary~\ref{cor:consistency_selectivity_barrier}.
The next section constructs such a gate.

\section{Consistency-Preserving Selective Discretization}
\label{sec:cpsd}

\subsection{CPS Gate and Order-Sharp Selectivity}
\label{subsec:cps_gate}

We use
\begin{equation}
    w_n
    =
    \tfrac12+\tfrac12\tanh(\kappa\Delta_n)\tanh(u_n),
    \qquad \kappa>0,
    \label{eq:cps_gate}
\end{equation}
with unconstrained selector $u_n\in\R$.

\begin{proposition}[Consistency envelope of the CPS gate]
\label{prop:cps_gate_envelope}
For \eqref{eq:cps_gate},
$\sup_u\lvert w(\Delta,u)-\tfrac12\rvert=\tfrac12\tanh(\kappa\Delta)\le\tfrac{\kappa}{2}\Delta$.
The gate therefore satisfies Theorem~\ref{thm:iff_consistency_envelope} for
every $\kappa>0$.
\label{eq:cps_gate_sup}
\end{proposition}

\begin{proposition}[Order-sharp selectivity]
\label{prop:order_sharp_selectivity}
The selectivity diameter of \eqref{eq:cps_gate} is
$\mathcal S_{\mathrm{CPS}}(\Delta)=\tanh(\kappa\Delta)$, and
$\mathcal S_{\mathrm{CPS}}(\Delta)=\kappa\Delta+O(\Delta^3)$ as
$\Delta\to0$. The selector therefore retains $\Theta(\Delta)$ variation, the
largest asymptotic scale compatible with
Corollary~\ref{cor:consistency_selectivity_barrier}.
\label{eq:cps_selectivity_expansion}
\end{proposition}

The elementary $\tanh$ bounds are recorded in
Appendix~\ref{app:cps_gate_sharpness}. For this parameterization,
$\partial w/\partial u=\tfrac12\tanh(\kappa\Delta)\operatorname{sech}^2(u)$,
so $\sup_u\lvert\partial w/\partial u\rvert=O(\Delta)$; the scheme-level
theorem concerns only the range.

Let $\Delta_{\mathrm{ref}}>0$ and $0<\rho_{\mathrm{ref}}<\tfrac12$ be a
reference step and a desired maximum midpoint departure. The condition
$\sup_u\lvert w(\Delta_{\mathrm{ref}},u)-\tfrac12\rvert=\rho_{\mathrm{ref}}$
gives the calibration
\begin{equation}
    \kappa=\operatorname{artanh}(2\rho_{\mathrm{ref}})/\Delta_{\mathrm{ref}}.
    \label{eq:kappa_calibration}
\end{equation}
Once the reference resolution and finite-step radius are fixed, $\kappa$ is
determined analytically.

\subsection{CPSD and Global Convergence}
\label{subsec:cpsd_global_convergence}

Substituting the gate into the shared-gate recurrence defines
$A_n^{\mathrm{CPS}}=(1-w_n)A_{n-1}+w_n A_n$ and
$E_n^{\mathrm{CPS}}=\exp(\Delta_n A_n^{\mathrm{CPS}})$.
\emph{Consistency-Preserving Selective Discretization} (\CPSD) is
\begin{equation}
    \bm h_n
    =
    E_n^{\mathrm{CPS}}\bm h_{n-1}
    +\Delta_n\bigl[(1-w_n)E_n^{\mathrm{CPS}}\bm f_{n-1}+w_n\bm f_n\bigr].
    \label{eq:cpsd_update}
\end{equation}
Interpolation is applied to the continuous generator before exponentiation.

\begin{corollary}[Local consistency of \CPSD]
\label{cor:cpsd_local_order}
Under Assumption~\ref{assump:cellwise_regularity}, the local defect of \CPSD\
satisfies $\norm{\bm\tau_n}=O(\Delta_n^3)$ uniformly over all selector
values $u_n$.
\end{corollary}

If $\norm{\bm h(0)}\le H_0$, the exact state on $[0,T]$ is bounded by
$H_T=e^{M_0 T}(H_0+TF_0)$, and
$\norm{\bm G(t)}\le G_T:=M_1 H_T+F_1+M_0 F_0$. Then
\begin{equation}
    \norm{\bm\tau_n}\le C_{\mathrm{loc}}\Delta_n^3,
    \qquad
    C_{\mathrm{loc}}=\tfrac{\kappa}{2}G_T+C_*.
    \label{eq:cps_local_constant}
\end{equation}

\begin{theorem}[Global second-order convergence]
\label{thm:cpsd_global_second_order}
Suppose Assumption~\ref{assump:cellwise_regularity} holds and
$\{\bm h_n\}$ is generated by \CPSD. Then
\begin{equation}
    \max_{0\le n\le N}\norm{\bm h_n-\bm h(t_n)}
    \le
    e^{M_0 T}\norm{\bm h_0-\bm h(0)}
    +e^{M_0 T}\,T\,C_{\mathrm{loc}}\Delta_{\max}^2.
    \label{eq:cps_global_bound}
\end{equation}
In particular, if the initial state is exact,
$\max_n\norm{\bm h_n-\bm h(t_n)}=O(\Delta_{\max}^2)$.
\label{eq:cps_global_second_order}
\end{theorem}

The bound applies to nonuniform meshes because
$\sum_n\Delta_n^3\le\Delta_{\max}^2\sum_n\Delta_n=T\Delta_{\max}^2$.
The proof is Appendix~\ref{app:proof_global_second_order}.

Let $P_{n:j}=E_n^{\mathrm{CPS}}\cdots E_j^{\mathrm{CPS}}$.

\begin{assumption}[Stable propagator]
\label{assump:stable_propagator}
There exist $K\ge1$ and $\gamma>0$ such that
$\norm{P_{n:j}}\le K e^{-\gamma(t_n-t_{j-1})}$ for all $1\le j\le n\le N$.
\label{eq:stable_propagator}
\end{assumption}

\begin{theorem}[Long-horizon error under stable propagation]
\label{thm:long_horizon_error}
Under Assumption~\ref{assump:stable_propagator}, if
$\norm{\bm\tau_n}\le C_{\mathrm{loc}}\Delta_n^3$, then
\begin{equation}
    \norm{\bm h_n-\bm h(t_n)}
    \le
    K e^{-\gamma t_n}\norm{\bm h_0-\bm h(0)}
    +K C_{\mathrm{loc}}\bigl(\gamma^{-1}+\Delta_{\max}\bigr)\Delta_{\max}^2.
    \label{eq:long_horizon_bound}
\end{equation}
\end{theorem}

The assumption does not require Hermitian or normal generators. Absolute
long-horizon error for unstable dynamics is not implied by local consistency
alone. Appendix~\ref{app:global_error_proofs} also gives an autoregressive
perturbation bound and a sufficient margin condition for greedy decoding.

\subsection{CPS-Mamba}
\label{subsec:cps_mamba}

Applied to Mamba-3, replace the right-endpoint generator by
\begin{equation}
    A_n^{\mathrm{CPS}}=(1-w_n)A_{n-1}+w_n A_n
    \label{eq:cps_mamba_generator}
\end{equation}
and the forcing weight by \eqref{eq:cps_gate}. The resulting recurrence is
\begin{equation}
    \bm h_n
    =
    e^{\Delta_n A_n^{\mathrm{CPS}}}\bm h_{n-1}
    +(1-w_n)\Delta_n e^{\Delta_n A_n^{\mathrm{CPS}}}\bm f_{n-1}
    +w_n\Delta_n\bm f_n.
    \label{eq:cps_mamba_recurrence}
\end{equation}
We call this model \CPSMamba. It uses the same two endpoints and one
recurrent predecessor as Mamba-3. In scalar form,
$h_n=\alpha_n h_{n-1}+\beta_n f_{n-1}+\gamma_n f_n$ with
$\alpha_n=\exp(\Delta_n A_n^{\mathrm{CPS}})$,
$\beta_n=(1-w_n)\Delta_n\alpha_n$, and $\gamma_n=w_n\Delta_n$. The number of
matrix exponentials is unchanged; adjacent-generator interpolation adds
elementwise work. Structural computational details are in
Appendix~\ref{app:computational_structure}.

\section{Numerical Verification}
\label{sec:numerical}

Manufactured solutions are used throughout: for a prescribed smooth
$\bm h^\star(t)$ and generator $A(t)$,
\begin{equation}
    \bm f(t)=\dot{\bm h}^\star(t)-A(t)\bm h^\star(t).
    \label{eq:manufactured_forcing}
\end{equation}
This keeps $\bm h^\star$ fixed while $A$ is varied.

\subsection{Methods and Evaluation}
\label{subsec:numerical_methods}

We compare four discretizations. Mamba-3 uses the right-endpoint generator
and a selective forcing weight. Envelope only constrains the forcing gate to
the $O(\Delta)$ envelope but retains $e^{\Delta_n A_n}$. Fixed midpoint uses
$w_n=\tfrac12$. \CPSMamba\ uses \eqref{eq:cps_gate} for both generator
interpolation and forcing. Global error is
$E(\Delta_{\max})=\max_n\norm{\bm h_n-\bm h^\star(t_n)}$; empirical order is
the slope of $\log E$ against $\log\Delta_{\max}$. Tests include a smooth
scalar system, a noncommuting $2\times2$ system, a stable rotating system,
random stable matrices, and nonuniform grids.

\subsection{Main Convergence}
\label{subsec:numerical_global}

\begin{figure}[t]
    \centering
    \includegraphics[width=\textwidth]
    {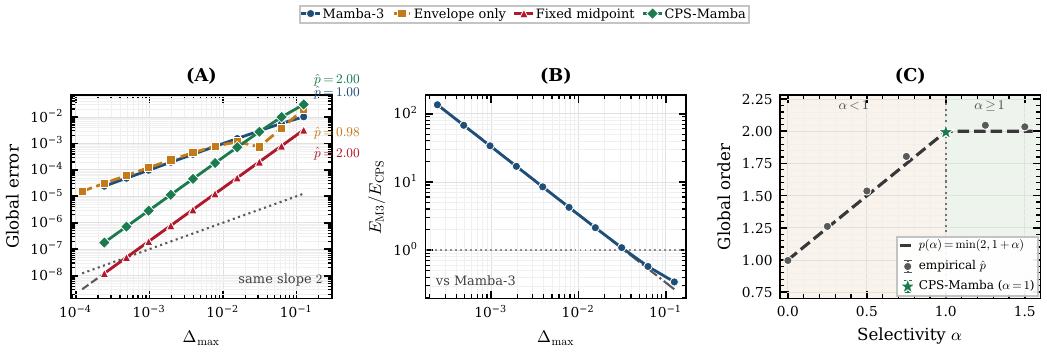}
    \caption{
    Consistency--selectivity tradeoff. (A)~Global error versus
    $\Delta_{\max}$: first-order Mamba-3 and Envelope only; second-order
    Fixed midpoint and \CPSMamba, sharing slope $2$ (Fixed midpoint has the
    smaller constant). (B)~Error ratio of Mamba-3 to \CPSMamba (not a ranking
    versus Fixed midpoint). (C)~Empirical order versus gate scale
    $\lvert w-\tfrac12\rvert=O(\Delta^\alpha)$, compared with
    $p(\alpha)=\min\{2,1+\alpha\}$.
    }
    \label{fig:consistency_selectivity_tradeoff}
\end{figure}

On the principal smooth systems, Mamba-3 gives global orders
$0.999$--$1.000$ and Envelope only $0.982$--$0.999$, in agreement with
Proposition~\ref{prop:mamba3_full_defect}. Fixed midpoint gives $2.000$ and
\CPSMamba\ $1.994$--$1.998$, matching
Theorem~\ref{thm:cpsd_global_second_order}. Fixed midpoint often has the
smaller error constant; the comparison of interest is order with
selectivity, not a ranking of raw constants.

\subsection{Barrier Law}
\label{subsec:numerical_barrier}

Replacing the gate scale by
$\sup_u\lvert w-\tfrac12\rvert=O(\Delta^\alpha)$ for
$\alpha\in\{0,0.25,0.5,0.75,1,1.25,1.5\}$ yields empirical orders
$0.996$, $1.261$, $1.536$, $1.804$, $1.992$, $2.046$, $2.035$, following
$p(\alpha)=\min\{2,1+\alpha\}$. Values slightly above two at the finest
scales are finite-grid regression effects. The transition to second order
occurs at $\alpha=1$, the CPS operating scale.

\subsection{Representative Trajectories}
\label{subsec:representative_solutions}

\begin{figure}[t]
    \centering
    \includegraphics[width=\textwidth]
    {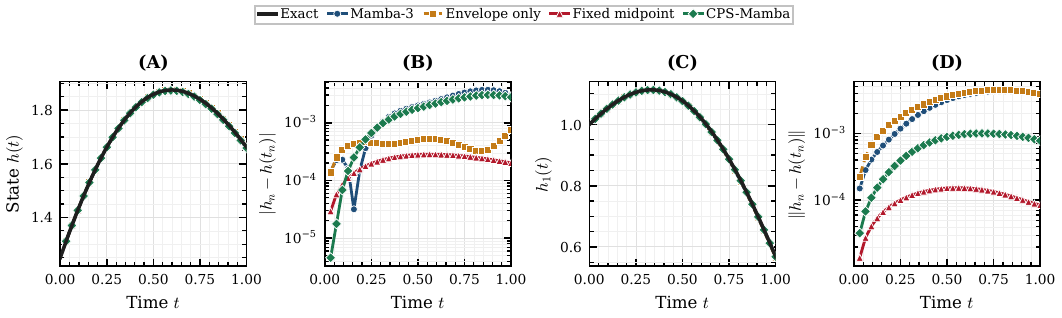}
    \caption{
    Representative trajectories and pointwise errors on a visualization mesh
    $N_{\mathrm{vis}}=32$ (not used for order fits). (A)--(B)~smooth system;
    (C)--(D)~oscillatory system. The first- versus second-order gap appears
    in the error panels.
    }
    \label{fig:representative_solutions}
\end{figure}

On this mesh all four schemes track the manufactured state; pointwise errors
separate the first-order family from Fixed midpoint and \CPSMamba.

\subsection{Additional Validation}
\label{subsec:numerical_nonuniform}

Local defects of the second-order methods have slopes near three
($2.998$--$3.000$); after subtracting
$\Delta^2(w-\tfrac12)\bm G(t)$, residuals scale as $3.00$--$3.02$
(Appendix~\ref{app:numerical_additional}). On alternating nonuniform meshes
with ratio $16{:}1$, \CPSMamba\ retains global order $1.996$. Across
amplitude and frequency extremes of $A(t)$, with $\bm h^\star$ held fixed,
Mamba-3 orders remain $0.991$--$1.011$ and \CPSMamba\ $1.982$--$1.989$.
Relative errors need not be monotone; isolated cancellation is retained in
the reported sweeps.

\section{Language Modeling Experiments}
\label{sec:language_modeling}

The remaining question is whether the consistency envelope is compatible
with practical sequence modeling. Fixed midpoint is the natural control:
it is second-order but nonselective.

\subsection{Setup}
\label{subsec:lm_setup}

Each model has approximately $78.25$M trainable parameters and is trained
for $100$M tokens using seeds $17$, $29$, and $43$.
Training uses the FineWeb-Edu $10$BT sample, with the same data ordering
and validation protocol for all four methods.
Architecture outside the state-space
recurrence is held fixed. Mamba-3 uses the released exponential-trapezoidal
recurrence \citep{lahoti2026mamba3}; Envelope only, Fixed midpoint, and
\CPSMamba\ differ only as in Section~\ref{sec:numerical}. The metric is
scheduled validation NLL. The consistency-critical path is evaluated in
FP32 for numerical stability; details are in Appendix~\ref{app:lm_details}.
All final \CPSMamba\ runs remained finite.

\subsection{Main Results}
\label{subsec:lm_results}

\begin{figure}[t]
    \centering
    \includegraphics[width=\textwidth]
    {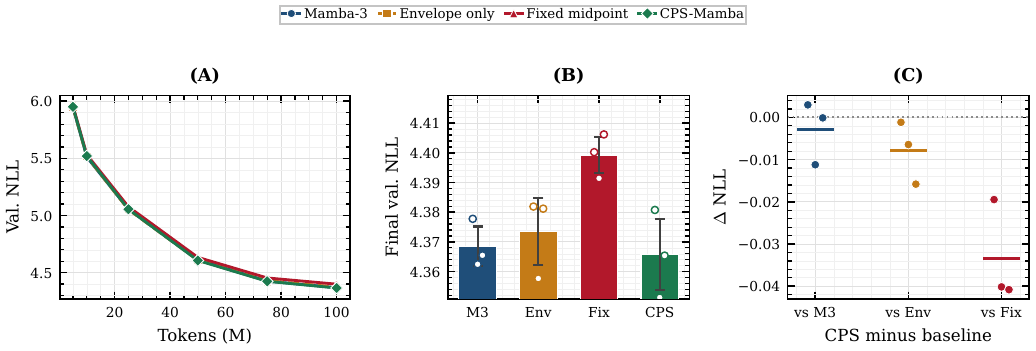}
    \caption{
    Controlled three-seed language modeling ($\approx 78.25$M parameters,
    $100$M tokens). \CPSMamba\ matches Mamba-3-level validation NLL and
    outperforms Fixed midpoint in every seed.
    (A) Scheduled validation NLL over training. (B)~final NLL on a zoomed axis (lower is better).
    (C)~paired $\Delta$ NLL of \CPSMamba\ versus each baseline (negative means
    \CPSMamba\ better).
    }
    \label{fig:language_modeling}
\end{figure}

\begin{table}[t]
    \centering
    \caption{
    Final scheduled validation NLL after $100$M tokens. Mean $\pm$ std.\
    over three seeds. Lower is better.
    }
    \label{tab:lm_results}
    \begin{tabular}{lcccc}
        \toprule
        Method & Seed 17 & Seed 29 & Seed 43 & Mean $\pm$ Std. \\
        \midrule
        Mamba-3 & 4.37777 & 4.36117 & 4.36677 & $4.36857 \pm 0.00662$ \\
        Envelope only & 4.38191 & 4.37215 & 4.36671 & $4.37359 \pm 0.01126$ \\
        Fixed midpoint & 4.40023 & 4.40493 & 4.39268 & $4.39928 \pm 0.00607$ \\
        \CPSMamba & 4.38075 & 4.34996 & 4.36667 & $\mathbf{4.36580 \pm 0.01205}$ \\
        \bottomrule
    \end{tabular}
\end{table}

The mean NLL difference \CPSMamba\ minus Mamba-3 is $-0.00278$. Across the
three seeds, \CPSMamba\ minus Mamba-3 is $+0.0030$, $-0.0112$, and
$-0.0001$. We interpret this as practical parity, not statistical
superiority. Against Fixed midpoint, the paired differences at the final
checkpoint are $-0.0195$, $-0.0402$, and $-0.0408$
(mean $-0.0335$), so \CPSMamba\ is better in all three seeds at
$100$M tokens. Its mean validation NLL is also lower at every
recorded checkpoint from $10$M to $100$M tokens.
Against Envelope only the mean paired difference is $-0.0078$, again in
favor of \CPSMamba\ on every seed. Document-level paired variation is
reported in Appendix~\ref{app:lm_document_level}.

\subsection{Gate Activity}
\label{subsec:lm_gate_activity}

\begin{figure}[t]
    \centering
    \includegraphics[width=\textwidth]
    {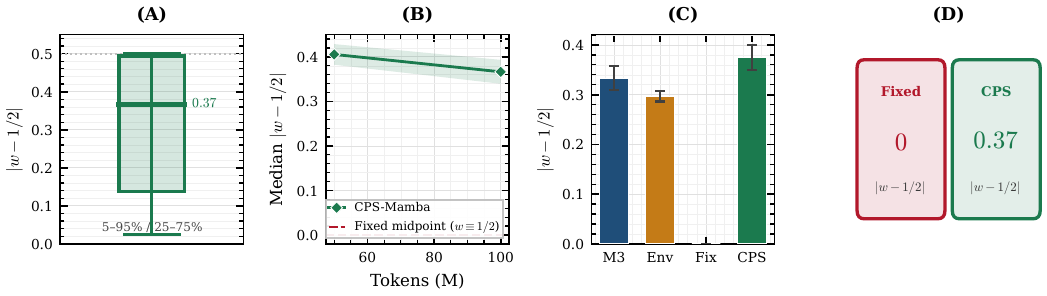}
    \caption{
    Selectivity diagnostics for \CPSMamba.
    (A)--(C)~The learned gate remains displaced from $w=\tfrac12$ on a
    substantial fraction of tokens. Fixed midpoint has
    $\lvert w-\tfrac12\rvert=0$ by construction, and the displacement does
    not collapse with training.
    (D)~late-training $|w-\tfrac12|$ summary from the same diagnostics as
    (A). Selector-gradient statements use only runs in which that quantity
    was measured; recorded median $\lvert\partial L/\partial u\rvert$ is
    $O(10^{-8})$. The figure claims a nontrivial gate location, not a large
    selector gradient.
    }
    \label{fig:selectivity_diagnostics}
\end{figure}

At a representative final checkpoint, the median midpoint displacement is
approximately $0.143$, with $71.7\%$ of measured gates satisfying
$\lvert w_n-\tfrac12\rvert>0.05$ and $10.5\%$ lying within $0.01$ of the
midpoint. The consistency envelope does not force the trained recurrence to
behave like Fixed midpoint at this resolution. Where selector gradients were
recorded they remain nonzero; we do not infer this from unmeasured runs.

\section{Discussion and Limitations}
\label{sec:discussion}

\subsection{Scope of the Consistency Result}
\label{subsec:discussion_error_constant}

The theorems concern convergence order under refinement, not the smallest
error at every finite step. Fixed midpoint often has a smaller cubic
constant because $w_n=\tfrac12$ exactly. The barrier
$\operatorname{diam}_u w(\Delta,u)=O(\Delta)$ constrains endpoint-weight
amplitude in the shared-gate family; other forms of input dependence in an
SSM need not vanish at the same rate. Necessity in
Theorem~\ref{thm:iff_consistency_envelope} is scheme-level: transferring it
to a neural manifold requires local realizability of the probe. The
order barrier of Theorem~\ref{thm:third_order_barrier} has the same two-endpoint, one-gate scope and does not
forbid richer numerical methods.

\subsection{Regularity and Dynamical Assumptions}
\label{subsec:discussion_jumps}

The main results assume $W^{2,\infty}$ coefficients within each cell.
Resolved kinks at grid points are allowed. An unknown interior jump cannot
be recovered uniformly from the two endpoints alone
(Appendix~\ref{app:jump_barrier}); this is an information limitation of any
endpoint rule. Theorem~\ref{thm:long_horizon_error} requires a stable
propagator and does not need normal generators. Unstable dynamics do not
yield a uniform absolute-error bound from local consistency alone.

\subsection{Architecture and Computation}
\label{subsec:discussion_compute}

\CPSMamba\ preserves one recurrent predecessor, two forcing endpoints, and
one exponential per step. Adjacent-generator interpolation adds elementwise
work and does not change the asymptotic scan structure. This is a structural
statement, not a claim of identical hardware throughput
(Appendix~\ref{app:computational_structure}).

\subsection{Empirical Limitations}
\label{subsec:discussion_empirical_scope}

The language-modeling experiment uses $\approx 78$M parameters, $100$M
tokens, and three seeds. It tests whether the consistency envelope destroys
the practical benefit of selectivity; it is not a state-of-the-art claim
across scales or domains. Autoregressive perturbation bounds do not imply
pathwise identity of stochastic samples. Document-level paired NLL versus
Mamba-3 varies by seed, consistent with practical parity rather than
uniform likelihood improvement.

\section{Conclusion}
\label{sec:conclusion}

Analyzing the full two-endpoint recurrence, rather than the forcing
quadrature alone, shows that the leading local defect is proportional to
$w_n-\tfrac12$ times $\bm G(t)$. Within the shared-gate family, a uniform cubic local defect holds if and only if the gate stays in an \(O(\Delta)\) envelope of the midpoint, which forces the endpoint-selectivity diameter to scale as \(O(\Delta)\).

\CPSD\ and \CPSMamba\ realize this sharp scale with the shared gate
\eqref{eq:cps_gate}. The resulting recurrence is globally second-order on
nonuniform meshes, extends to stable long horizons, and retains the original
two-endpoint structure.

Numerical tests recover the predicted orders and the law
$p(\alpha)=\min\{2,1+\alpha\}$. In the controlled language-modeling
comparison, \CPSMamba\ remains at practical parity with Mamba-3, outperforms
Fixed midpoint in every seed, and keeps a data-dependent gate. Second-order
consistency does not require eliminating selectivity; it requires
parameterizing endpoint asymmetry at the resolution of the underlying
dynamics.

\newpage

\bibliography{main}
\bibliographystyle{tmlr}

\appendix

% ================================================================
% A. TECHNICAL PRELIMINARIES
% ================================================================

\section{Technical Preliminaries}
\label{app:preliminaries}

This appendix collects the notation and auxiliary estimates used in the
proofs. Throughout, $\norm{\cdot}$ denotes a vector norm and its induced
matrix norm. All constants may depend on the fixed time horizon and the
regularity bounds in Assumption~\ref{assump:cellwise_regularity}, but not on
the temporal step size or the selector value.

Consider one temporal cell
\begin{equation}
    [t,t+\Delta],
\end{equation}
and write
\begin{equation}
    A=A(t),
    \qquad
    A_+=A(t+\Delta),
    \qquad
    \bm f=\bm f(t),
    \qquad
    \bm f_+=\bm f(t+\Delta).
\end{equation}
For a selector weight $w\in[0,1]$, define
\begin{equation}
    A^w
    =
    (1-w)A+wA_+.
    \label{eq:app_Aw}
\end{equation}
The associated exponential transition is
\begin{equation}
    E^w
    =
    e^{\Delta A^w}.
    \label{eq:app_Ew}
\end{equation}

The exact state at the left endpoint is denoted by
\begin{equation}
    \bm h=\bm h(t).
\end{equation}
The numerical one-step map is
\begin{equation}
    \Psi^w(\bm h)
    =
    E^w\bm h
    +
    \Delta
    \left[
        (1-w)E^w\bm f
        +
        w\bm f_+
    \right].
    \label{eq:app_one_step_map}
\end{equation}

For nonuniform meshes,
\begin{equation}
    0=t_0<t_1<\cdots<t_N=T,
\end{equation}
we use
\begin{equation}
    \Delta_n=t_n-t_{n-1},
    \qquad
    \Delta_{\max}=\max_n\Delta_n.
\end{equation}

\subsection{Bounds for the Exact State}
\label{app:exact_state_bound}

We first record a uniform bound for the exact solution.

\begin{lemma}[Exact state bound]
\label{lem:exact_state_bound}
Suppose
\begin{equation}
    \norm{A(t)}\le M_0,
    \qquad
    \norm{\bm f(t)}\le F_0
\end{equation}
for $t\in[0,T]$. If
\begin{equation}
    \norm{\bm h(0)}\le H_0,
\end{equation}
then
\begin{equation}
    \norm{\bm h(t)}
    \le
    H_T
    :=
    e^{M_0T}
    \left(
        H_0+TF_0
    \right)
    \label{eq:app_HT}
\end{equation}
for every $t\in[0,T]$.
\end{lemma}

\begin{proof}
From the variation-of-constants representation,
\begin{equation}
    \bm h(t)
    =
    \Phi(t,0)\bm h(0)
    +
    \int_0^t
    \Phi(t,s)\bm f(s)\,\dd s,
\end{equation}
where the exact propagator satisfies
\begin{equation}
    \norm{\Phi(t,s)}
    \le
    e^{M_0(t-s)}.
\end{equation}
Therefore,
\begin{align}
    \norm{\bm h(t)}
    &\le
    e^{M_0t}H_0
    +
    \int_0^t
    e^{M_0(t-s)}F_0\,\dd s
    \\
    &\le
    e^{M_0T}
    \left(
        H_0+tF_0
    \right)
    \\
    &\le
    e^{M_0T}
    \left(
        H_0+TF_0
    \right).
\end{align}
\end{proof}

The leading-defect coefficient
\begin{equation}
    \bm G(t)
    =
    A'(t)\bm h(t)
    +
    \bm f'(t)
    -
    A(t)\bm f(t)
\end{equation}
therefore satisfies the uniform bound
\begin{equation}
    \norm{\bm G(t)}
    \le
    G_T,
    \label{eq:app_GT_bound}
\end{equation}
where
\begin{equation}
    G_T
    =
    M_1H_T+F_1+M_0F_0.
    \label{eq:app_GT}
\end{equation}

\subsection{Cellwise Taylor Expansions}
\label{app:taylor_expansions}

The cellwise $W^{2,\infty}$ assumption gives second-order expansions with
uniform remainder bounds.

\begin{lemma}[Coefficient expansions]
\label{lem:coefficient_expansions}
Under Assumption~\ref{assump:cellwise_regularity},
\begin{equation}
    A_+
    =
    A+\Delta A'(t)+\bm R_A,
    \label{eq:app_A_expansion}
\end{equation}
and
\begin{equation}
    \bm f_+
    =
    \bm f+\Delta\bm f'(t)+\bm R_f,
    \label{eq:app_f_expansion}
\end{equation}
where
\begin{equation}
    \norm{\bm R_A}
    \le
    \frac{M_2}{2}\Delta^2,
    \qquad
    \norm{\bm R_f}
    \le
    \frac{F_2}{2}\Delta^2.
    \label{eq:app_coefficient_remainder_bounds}
\end{equation}
\end{lemma}

Consequently,
\begin{equation}
    A^w
    =
    A+w\Delta A'(t)+\bm R_{A^w},
    \label{eq:app_Aw_expansion}
\end{equation}
with
\begin{equation}
    \norm{\bm R_{A^w}}
    \le
    \frac{M_2}{2}\Delta^2
    \label{eq:app_Aw_remainder}
\end{equation}
uniformly over $w\in[0,1]$.

\subsection{Matrix Exponential Expansion}
\label{app:matrix_expansion}

The following estimate controls the transition used by the numerical scheme.

\begin{lemma}[Uniform expansion of the interpolated transition]
\label{lem:exp_transition}
Under Assumption~\ref{assump:cellwise_regularity},
\begin{equation}
    e^{\Delta A^w}
    =
    I
    +
    \Delta A
    +
    \Delta^2
    \left(
        wA'(t)
        +
        \frac12 A^2
    \right)
    +
    \bm R_E,
    \label{eq:app_exp_transition}
\end{equation}
where
\begin{equation}
    \norm{\bm R_E}
    \le
    C_E\Delta^3
    \label{eq:app_exp_transition_bound}
\end{equation}
for sufficiently small $\Delta$, uniformly over $w\in[0,1]$.
\end{lemma}

\begin{proof}
Using
\eqref{eq:app_Aw_expansion},
\begin{equation}
    \Delta A^w
    =
    \Delta A
    +
    w\Delta^2A'(t)
    +
    O(\Delta^3).
\end{equation}
The matrix exponential series gives
\begin{equation}
    e^{\Delta A^w}
    =
    I
    +
    \Delta A^w
    +
    \frac12
    \Delta^2(A^w)^2
    +
    \sum_{k=3}^{\infty}
    \frac{\Delta^k(A^w)^k}{k!}.
\end{equation}
Since
\begin{equation}
    A^w=A+O(\Delta),
\end{equation}
we have
\begin{equation}
    (A^w)^2
    =
    A^2+O(\Delta).
\end{equation}
Therefore,
\begin{equation}
    \frac12\Delta^2(A^w)^2
    =
    \frac12\Delta^2A^2
    +
    O(\Delta^3).
\end{equation}
The terms of order three and higher in the exponential series are uniformly
bounded by
\begin{equation}
    C\Delta^3
\end{equation}
because
\begin{equation}
    \norm{A^w}
    \le
    M_0+M_1\Delta+\frac12M_2\Delta^2
\end{equation}
for sufficiently small $\Delta$. Combining the terms gives
\eqref{eq:app_exp_transition}.
\end{proof}

A useful stability consequence is
\begin{equation}
    \norm{E^w}
    \le
    e^{\Delta\norm{A^w}}.
    \label{eq:app_exp_norm}
\end{equation}
Since $A^w$ is a convex combination of $A(t)$ and $A(t+\Delta)$,
\begin{equation}
    \norm{A^w}
    \le
    M_0,
\end{equation}
and therefore
\begin{equation}
    \boxed{
    \norm{E^w}
    \le
    e^{M_0\Delta}.
    }
    \label{eq:app_transition_stability}
\end{equation}

\subsection{Expansion of the Exact Solution}
\label{app:exact_solution_expansion}

Differentiating the continuous system gives
\begin{equation}
    \ddot{\bm h}
    =
    A'\bm h
    +
    A\dot{\bm h}
    +
    \bm f'.
\end{equation}
Using
\begin{equation}
    \dot{\bm h}
    =
    A\bm h+\bm f,
\end{equation}
we obtain
\begin{equation}
    \ddot{\bm h}
    =
    A'\bm h
    +
    A^2\bm h
    +
    A\bm f
    +
    \bm f'.
    \label{eq:app_h_second_derivative}
\end{equation}

Under the cellwise regularity assumption, $\ddot{\bm h}$ is Lipschitz on each
resolved cell. Hence
\begin{align}
    \bm h(t+\Delta)
    &=
    \bm h
    +
    \Delta
    \left(
        A\bm h+\bm f
    \right)
    \nonumber\\
    &\quad+
    \frac{\Delta^2}{2}
    \left(
        A'\bm h
        +
        A^2\bm h
        +
        A\bm f
        +
        \bm f'
    \right)
    +
    \bm R_h,
    \label{eq:app_exact_state_expansion}
\end{align}
where
\begin{equation}
    \norm{\bm R_h}
    \le
    C_h\Delta^3.
    \label{eq:app_exact_state_remainder}
\end{equation}

No third derivative of $A$ or $\bm f$ is required for this bound. The
$W^{2,\infty}$ assumptions are sufficient because the third derivative of the
state can be controlled almost everywhere by $A$, $A'$, $A''$, $\bm f$,
$\bm f'$, and $\bm f''$ together with the state bound from
Lemma~\ref{lem:exact_state_bound}.

\subsection{A Uniform Local Remainder Constant}
\label{app:local_remainder_constant}

Combining Lemmas~\ref{lem:coefficient_expansions} and
\ref{lem:exp_transition} with
\eqref{eq:app_exact_state_expansion} yields a uniform constant
$C_*$ such that
\begin{equation}
    \norm{
        \Psi^w(\bm h(t))
        -
        \bm h(t+\Delta)
        -
        \Delta^2
        \left(
            w-\frac12
        \right)
        \bm G(t)
    }
    \le
    C_*\Delta^3.
    \label{eq:app_uniform_local_remainder}
\end{equation}
The constant can be chosen independently of $w$ because
\begin{equation}
    0\le w\le1.
\end{equation}

For the CPS gate,
\begin{equation}
    \left|
        w-\frac12
    \right|
    \le
    \frac{\kappa}{2}\Delta,
\end{equation}
so
\eqref{eq:app_uniform_local_remainder} immediately gives
\begin{equation}
    \norm{\bm\tau_n}
    \le
    \left(
        \frac{\kappa}{2}G_T+C_*
    \right)
    \Delta_n^3.
    \label{eq:app_local_cps_bound}
\end{equation}
This is the local estimate used in
Theorem~\ref{thm:cpsd_global_second_order}.

\subsection{Nonuniform Grid Identities}
\label{app:nonuniform_identity}

The global second-order rate on nonuniform meshes relies only on
\begin{equation}
    \Delta_n
    \le
    \Delta_{\max}.
\end{equation}
Therefore,
\begin{equation}
    \Delta_n^3
    \le
    \Delta_{\max}^2\Delta_n.
\end{equation}
Summing over the mesh gives
\begin{equation}
    \boxed{
    \sum_{n=1}^{N}
    \Delta_n^3
    \le
    T\Delta_{\max}^2.
    }
    \label{eq:app_nonuniform_cubic_sum}
\end{equation}
No lower bound on the individual step sizes is needed.

For the long-horizon argument, we also use
\begin{equation}
    \sum_{j=1}^{n}
    e^{-\gamma(t_n-t_j)}
    \Delta_j
    \le
    \frac{1}{\gamma}
    +
    \Delta_{\max}.
    \label{eq:app_exponential_sum}
\end{equation}
This follows by comparing the discrete weighted sum with the integral of
$e^{-\gamma(t_n-s)}$ over $[0,t_n]$ and accounting for one terminal cell.

The estimates collected here will be used repeatedly in the proofs that
follow.

% ================================================================
% B. PROOFS OF THE FULL-RECURRENCE DEFECT EXPANSIONS
% ================================================================

\section{Proofs of the Full-Recurrence Defect Expansions}
\label{app:full_defect_proofs}

This appendix proves the local expansions used in
Section~\ref{sec:full_consistency}. We first establish the defect formula for
the shared-gate family and then derive the corresponding expression for the
Mamba-3 recurrence.

\subsection{Proof of Theorem~\ref{thm:full_leading_defect}}
\label{app:proof_full_leading_defect}

Fix a resolved cell $[t,t+\Delta]$ and write
\begin{equation}
    A=A(t),
    \qquad
    A_+=A(t+\Delta),
    \qquad
    \bm f=\bm f(t),
    \qquad
    \bm f_+=\bm f(t+\Delta),
    \qquad
    \bm h=\bm h(t).
\end{equation}
Let
\begin{equation}
    A^w=(1-w)A+wA_+,
    \qquad
    E^w=e^{\Delta A^w}.
\end{equation}

By Lemma~\ref{lem:coefficient_expansions},
\begin{equation}
    A_+
    =
    A+\Delta A'(t)+\bm R_A,
    \qquad
    \norm{\bm R_A}
    \le
    \frac{M_2}{2}\Delta^2,
    \label{eq:proof_Aplus}
\end{equation}
and
\begin{equation}
    \bm f_+
    =
    \bm f+\Delta\bm f'(t)+\bm R_f,
    \qquad
    \norm{\bm R_f}
    \le
    \frac{F_2}{2}\Delta^2.
    \label{eq:proof_fplus}
\end{equation}
Therefore
\begin{equation}
    A^w
    =
    A+w\Delta A'(t)+\bm R_{A^w},
    \qquad
    \norm{\bm R_{A^w}}
    \le
    \frac{M_2}{2}\Delta^2,
    \label{eq:proof_Aw}
\end{equation}
uniformly for $w\in[0,1]$.

Lemma~\ref{lem:exp_transition} gives
\begin{equation}
    E^w
    =
    I+\Delta A
    +
    \Delta^2
    \left(
        wA'(t)+\frac12A^2
    \right)
    +
    \bm R_E,
    \label{eq:proof_Ew}
\end{equation}
with
\begin{equation}
    \norm{\bm R_E}
    \le
    C_E\Delta^3.
    \label{eq:proof_RE_bound}
\end{equation}

We analyze the transition and forcing contributions separately.

The transition contribution satisfies
\begin{align}
    E^w\bm h
    &=
    \bm h
    +
    \Delta A\bm h
    \nonumber\\
    &\quad+
    \Delta^2
    \left(
        wA'(t)\bm h
        +
        \frac12A^2\bm h
    \right)
    +
    \bm r_{\mathrm{tr}},
    \label{eq:proof_transition_part}
\end{align}
where
\begin{equation}
    \norm{\bm r_{\mathrm{tr}}}
    \le
    C_E H_T\Delta^3.
    \label{eq:proof_transition_remainder}
\end{equation}

For the left forcing endpoint,
\begin{align}
    E^w\bm f
    &=
    \bm f
    +
    \Delta A\bm f
    +
    \bm r_{Ef},
    \label{eq:proof_Ef}
\end{align}
where the omitted second-order terms are harmless because
$E^w\bm f$ is multiplied by an additional factor $\Delta$ in the scheme.
More precisely, there exists $C_{Ef}<\infty$ such that
\begin{equation}
    \norm{\bm r_{Ef}}
    \le
    C_{Ef}\Delta^2.
    \label{eq:proof_Ef_remainder}
\end{equation}
The constant can be chosen independently of $w$.

Using \eqref{eq:proof_fplus},
\begin{align}
    &(1-w)E^w\bm f+w\bm f_+
    \nonumber\\
    &=
    (1-w)
    \left(
        \bm f+\Delta A\bm f+\bm r_{Ef}
    \right)
    +
    w
    \left(
        \bm f+\Delta\bm f'(t)+\bm R_f
    \right)
    \nonumber\\
    &=
    \bm f
    +
    \Delta
    \left[
        (1-w)A\bm f
        +
        w\bm f'(t)
    \right]
    +
    \bm r_{\mathrm{for}},
    \label{eq:proof_forcing_bracket}
\end{align}
where
\begin{equation}
    \norm{\bm r_{\mathrm{for}}}
    \le
    C_{\mathrm{for}}\Delta^2
    \label{eq:proof_forcing_bracket_remainder}
\end{equation}
for a constant independent of $w$.

Multiplying by $\Delta$ gives
\begin{align}
    &\Delta
    \left[
        (1-w)E^w\bm f+w\bm f_+
    \right]
    \nonumber\\
    &=
    \Delta\bm f
    +
    \Delta^2
    \left[
        (1-w)A\bm f
        +
        w\bm f'(t)
    \right]
    +
    \bm r_{\mathrm{F}},
    \label{eq:proof_forcing_total}
\end{align}
with
\begin{equation}
    \norm{\bm r_{\mathrm{F}}}
    \le
    C_{\mathrm{for}}\Delta^3.
    \label{eq:proof_forcing_total_remainder}
\end{equation}

Combining
\eqref{eq:proof_transition_part} and
\eqref{eq:proof_forcing_total}, the numerical update satisfies
\begin{align}
    \Psi^w(\bm h)
    &=
    \bm h
    +
    \Delta
    \left(
        A\bm h+\bm f
    \right)
    \nonumber\\
    &\quad+
    \Delta^2
    \left[
        wA'(t)\bm h
        +
        \frac12A^2\bm h
        +
        (1-w)A\bm f
        +
        w\bm f'(t)
    \right]
    +
    \bm r_{\Psi},
    \label{eq:proof_scheme_expansion}
\end{align}
where
\begin{equation}
    \norm{\bm r_{\Psi}}
    \le
    C_{\Psi}\Delta^3,
    \qquad
    C_{\Psi}
    :=
    C_EH_T+C_{\mathrm{for}}.
    \label{eq:proof_scheme_remainder}
\end{equation}

For the exact solution,
\eqref{eq:app_h_second_derivative} gives
\begin{equation}
    \ddot{\bm h}(t)
    =
    A'(t)\bm h
    +
    A^2\bm h
    +
    A\bm f
    +
    \bm f'(t).
\end{equation}
Hence
\begin{align}
    \bm h(t+\Delta)
    &=
    \bm h
    +
    \Delta
    \left(
        A\bm h+\bm f
    \right)
    \nonumber\\
    &\quad+
    \frac{\Delta^2}{2}
    \left[
        A'(t)\bm h
        +
        A^2\bm h
        +
        A\bm f
        +
        \bm f'(t)
    \right]
    +
    \bm R_h,
    \label{eq:proof_exact_expansion}
\end{align}
where
\begin{equation}
    \norm{\bm R_h}
    \le
    C_h\Delta^3.
    \label{eq:proof_exact_remainder}
\end{equation}

Subtracting \eqref{eq:proof_exact_expansion} from
\eqref{eq:proof_scheme_expansion}, the first-order terms cancel exactly.
The coefficient of $\Delta^2$ is
\begin{align}
    &wA'(t)\bm h
    -
    \frac12A'(t)\bm h
    \nonumber\\
    &\quad+
    (1-w)A\bm f
    -
    \frac12A\bm f
    \nonumber\\
    &\quad+
    w\bm f'(t)
    -
    \frac12\bm f'(t)
    \nonumber\\
    &=
    \left(
        w-\frac12
    \right)
    \left[
        A'(t)\bm h
        +
        \bm f'(t)
        -
        A\bm f
    \right].
    \label{eq:proof_defect_factorization}
\end{align}

Defining
\begin{equation}
    \bm G(t)
    =
    A'(t)\bm h(t)
    +
    \bm f'(t)
    -
    A(t)\bm f(t),
\end{equation}
we obtain
\begin{equation}
    \boxed{
    \Psi^w(\bm h(t))
    -
    \bm h(t+\Delta)
    =
    \Delta^2
    \left(
        w-\frac12
    \right)
    \bm G(t)
    +
    \bm R(t,\Delta,w)
    }.
    \label{eq:proof_final_shared_defect}
\end{equation}
The remainder is
\begin{equation}
    \bm R(t,\Delta,w)
    =
    \bm r_{\Psi}-\bm R_h,
\end{equation}
and therefore
\begin{equation}
    \norm{
        \bm R(t,\Delta,w)
    }
    \le
    \left(
        C_{\Psi}+C_h
    \right)
    \Delta^3.
\end{equation}
Thus one may take
\begin{equation}
    C_*
    =
    C_{\Psi}+C_h.
\end{equation}
All constants above are uniform over $w\in[0,1]$, which proves
Theorem~\ref{thm:full_leading_defect}. Setting $w=\tfrac12$ in
\eqref{eq:proof_final_shared_defect} yields
Corollary~\ref{cor:midpoint_cancellation}. If
$w=\tfrac12+\varepsilon(\Delta,u)$, the same expansion gives
$\Psi^w(\bm h(t))-\bm h(t+\Delta)=\Delta^2\varepsilon(\Delta,u)\bm G(t)+O(\Delta^3)$.

\subsection{Proof of Proposition~\ref{prop:mamba3_full_defect}}
\label{app:proof_mamba3_defect}

We now derive the full defect of the Mamba-3 recurrence. Its one-step map is
\begin{equation}
    \Psi^{\mathrm{M3}}(\bm h)
    =
    E_+\bm h
    +
    \Delta
    \left[
        (1-\lambda)E_+\bm f
        +
        \lambda\bm f_+
    \right],
    \label{eq:app_m3_map}
\end{equation}
where
\begin{equation}
    E_+
    =
    e^{\Delta A_+}.
\end{equation}

From
\eqref{eq:proof_Aplus},
\begin{equation}
    A_+
    =
    A+\Delta A'(t)+O(\Delta^2).
\end{equation}
Hence
\begin{equation}
    \Delta A_+
    =
    \Delta A+\Delta^2A'(t)+O(\Delta^3).
\end{equation}
Expanding the exponential gives
\begin{equation}
    E_+
    =
    I
    +
    \Delta A
    +
    \Delta^2
    \left(
        A'(t)+\frac12A^2
    \right)
    +
    O(\Delta^3).
    \label{eq:app_m3_transition_expansion}
\end{equation}

Therefore
\begin{align}
    E_+\bm h
    &=
    \bm h
    +
    \Delta A\bm h
    \nonumber\\
    &\quad+
    \Delta^2
    \left[
        A'(t)\bm h
        +
        \frac12A^2\bm h
    \right]
    +
    O(\Delta^3).
    \label{eq:app_m3_transition_state}
\end{align}

For the forcing term,
\begin{equation}
    E_+\bm f
    =
    \bm f+\Delta A\bm f+O(\Delta^2),
    \label{eq:app_m3_Ef}
\end{equation}
and
\begin{equation}
    \bm f_+
    =
    \bm f+\Delta\bm f'(t)+O(\Delta^2).
    \label{eq:app_m3_fplus}
\end{equation}
It follows that
\begin{align}
    &(1-\lambda)E_+\bm f
    +
    \lambda\bm f_+
    \nonumber\\
    &=
    \bm f
    +
    \Delta
    \left[
        (1-\lambda)A\bm f
        +
        \lambda\bm f'(t)
    \right]
    +
    O(\Delta^2).
    \label{eq:app_m3_forcing_bracket}
\end{align}
After multiplication by $\Delta$,
\begin{align}
    &\Delta
    \left[
        (1-\lambda)E_+\bm f
        +
        \lambda\bm f_+
    \right]
    \nonumber\\
    &=
    \Delta\bm f
    +
    \Delta^2
    \left[
        (1-\lambda)A\bm f
        +
        \lambda\bm f'(t)
    \right]
    +
    O(\Delta^3).
    \label{eq:app_m3_forcing_total}
\end{align}

Combining the transition and forcing expansions gives
\begin{align}
    \Psi^{\mathrm{M3}}(\bm h)
    &=
    \bm h
    +
    \Delta
    \left(
        A\bm h+\bm f
    \right)
    \nonumber\\
    &\quad+
    \Delta^2
    \left[
        A'(t)\bm h
        +
        \frac12A^2\bm h
        +
        (1-\lambda)A\bm f
        +
        \lambda\bm f'(t)
    \right]
    +
    O(\Delta^3).
    \label{eq:app_m3_scheme_expansion}
\end{align}

Subtracting the exact expansion
\eqref{eq:proof_exact_expansion}, the second-order coefficient becomes
\begin{align}
    &A'(t)\bm h
    -
    \frac12A'(t)\bm h
    \nonumber\\
    &\quad+
    (1-\lambda)A\bm f
    -
    \frac12A\bm f
    \nonumber\\
    &\quad+
    \lambda\bm f'(t)
    -
    \frac12\bm f'(t)
    \nonumber\\
    &=
    \frac12A'(t)\bm h
    +
    \left(
        \lambda-\frac12
    \right)
    \left[
        \bm f'(t)-A\bm f
    \right].
    \label{eq:app_m3_factorization}
\end{align}

Therefore
\begin{equation}
    \boxed{
    \Psi^{\mathrm{M3}}(\bm h(t))
    -
    \bm h(t+\Delta)
    =
    \Delta^2
    \left[
        \frac12A'(t)\bm h(t)
        +
        \left(
            \lambda-\frac12
        \right)
        \left(
            \bm f'(t)-A(t)\bm f(t)
        \right)
    \right]
    +
    O(\Delta^3)
    }.
    \label{eq:app_m3_final_defect}
\end{equation}
This proves Proposition~\ref{prop:mamba3_full_defect}.

\subsection{Why Correcting the Forcing Weight Is Insufficient}
\label{app:proof_forcing_not_full}

Suppose
\begin{equation}
    \lambda
    =
    \frac12+\eta(\Delta),
    \qquad
    \eta(\Delta)=O(\Delta).
\end{equation}
Then
\begin{equation}
    \Delta^2
    \eta(\Delta)
    \left(
        \bm f'(t)-A(t)\bm f(t)
    \right)
    =
    O(\Delta^3).
\end{equation}
Equation~\eqref{eq:app_m3_final_defect} reduces to
\begin{equation}
    \Psi^{\mathrm{M3}}(\bm h(t))
    -
    \bm h(t+\Delta)
    =
    \frac{\Delta^2}{2}
    A'(t)\bm h(t)
    +
    O(\Delta^3).
    \label{eq:app_m3_forcing_repaired}
\end{equation}

If the problem class contains a system for which
\begin{equation}
    A'(t)\bm h(t)\neq0,
\end{equation}
the coefficient of $\Delta^2$ is nonzero at that point. The local defect is
therefore generically of order $\Delta^2$, not $\Delta^3$.

This proves
Corollary~\ref{cor:forcing_not_full}.

A forcing-free example makes the point particularly clear. Take
\begin{equation}
    \bm f(t)\equiv0.
\end{equation}
Then $\lambda$ does not affect the update at all, while
\eqref{eq:app_m3_final_defect} becomes
\begin{equation}
    \Psi^{\mathrm{M3}}(\bm h(t))
    -
    \bm h(t+\Delta)
    =
    \frac{\Delta^2}{2}
    A'(t)\bm h(t)
    +
    O(\Delta^3).
\end{equation}
The remaining defect is therefore entirely attributable to the approximation
of the time-varying transition.

% ================================================================
% C. PROOFS OF THE CONSISTENCY ENVELOPE AND BARRIERS
% ================================================================

\section{Proofs of the Consistency Envelope and Barriers}
\label{app:barrier_proofs}

This appendix collects the proofs underlying the consistency envelope, the
consistency--selectivity barrier, the continuous order law, and the maximal
order result for the one-gate two-endpoint family.

\subsection{Proof of Theorem~\ref{thm:iff_consistency_envelope}}
\label{app:proof_iff_envelope}

Recall that the shared-gate local defect satisfies
\begin{equation}
    \Psi^{w(\Delta,u)}(\bm h(t))
    -
    \bm h(t+\Delta)
    =
    \Delta^2
    \left(
        w(\Delta,u)-\frac12
    \right)
    \bm G(t)
    +
    \bm R(t,\Delta,u),
    \label{eq:app_iff_start}
\end{equation}
with
\begin{equation}
    \norm{
        \bm R(t,\Delta,u)
    }
    \le
    C_*\Delta^3
    \label{eq:app_iff_remainder}
\end{equation}
uniformly over the selector.

We prove the two directions separately.

\paragraph{Sufficiency.}
Suppose there exists $K>0$ such that
\begin{equation}
    \sup_u
    \left|
        w(\Delta,u)-\frac12
    \right|
    \le
    K\Delta
    \label{eq:app_iff_suff_assumption}
\end{equation}
for all sufficiently small $\Delta$.

Using the bound
\begin{equation}
    \norm{\bm G(t)}
    \le
    G_T,
\end{equation}
equation~\eqref{eq:app_iff_start} gives
\begin{align}
    \sup_u
    \norm{
        \Psi^{w(\Delta,u)}(\bm h(t))
        -
        \bm h(t+\Delta)
    }
    &\le
    \Delta^2
    \sup_u
    \left|
        w(\Delta,u)-\frac12
    \right|
    G_T
    +
    C_*\Delta^3
    \\
    &\le
    \left(
        KG_T+C_*
    \right)
    \Delta^3.
    \label{eq:app_iff_suff_result}
\end{align}
Thus the local defect is uniformly cubic.

\paragraph{Necessity.}
Consider the probe system from
Assumption~\ref{assump:probe_richness}:
\begin{equation}
    A(t)=0,
    \qquad
    h(0)=0,
    \qquad
    f(t)=tv,
    \qquad
    v\neq0.
    \label{eq:app_affine_probe}
\end{equation}
The exact solution is
\begin{equation}
    h(t)
    =
    \frac12 t^2v,
\end{equation}
so over the first cell
\begin{equation}
    h(\Delta)
    =
    \frac12\Delta^2v.
    \label{eq:app_affine_exact}
\end{equation}

Since the generator vanishes,
\begin{equation}
    E^w=I.
\end{equation}
Also,
\begin{equation}
    f(0)=0,
    \qquad
    f(\Delta)=\Delta v.
\end{equation}
The numerical update therefore becomes
\begin{equation}
    \Psi^{w(\Delta,u)}(h(0))
    =
    w(\Delta,u)\Delta^2v.
    \label{eq:app_affine_numerical}
\end{equation}
Subtracting \eqref{eq:app_affine_exact} yields the exact defect
\begin{equation}
    \Psi^{w(\Delta,u)}(h(0))
    -
    h(\Delta)
    =
    \Delta^2
    \left(
        w(\Delta,u)-\frac12
    \right)v.
    \label{eq:app_affine_exact_defect}
\end{equation}

Suppose the scheme is uniformly second-order consistent. Then there exists a
constant $C$ such that
\begin{equation}
    \sup_u
    \norm{
        \Psi^{w(\Delta,u)}(h(0))
        -
        h(\Delta)
    }
    \le
    C\Delta^3.
    \label{eq:app_uniform_cubic_probe}
\end{equation}
Using \eqref{eq:app_affine_exact_defect},
\begin{equation}
    \Delta^2
    \sup_u
    \left|
        w(\Delta,u)-\frac12
    \right|
    \norm{v}
    \le
    C\Delta^3.
\end{equation}
Because $\norm{v}>0$,
\begin{equation}
    \sup_u
    \left|
        w(\Delta,u)-\frac12
    \right|
    \le
    \frac{C}{\norm{v}}\Delta.
    \label{eq:app_necessity_envelope}
\end{equation}
This proves the necessity direction and completes the proof of
Theorem~\ref{thm:iff_consistency_envelope}.

\subsection{Proof of Corollary~\ref{cor:consistency_selectivity_barrier}}
\label{app:proof_selectivity_barrier}

Suppose
\begin{equation}
    \sup_u
    \left|
        w(\Delta,u)-\frac12
    \right|
    \le
    K\Delta.
    \label{eq:app_centered_envelope}
\end{equation}
For any two selector values $u$ and $v$,
\begin{align}
    \left|
        w(\Delta,u)-w(\Delta,v)
    \right|
    &\le
    \left|
        w(\Delta,u)-\frac12
    \right|
    +
    \left|
        w(\Delta,v)-\frac12
    \right|
    \\
    &\le
    2K\Delta.
\end{align}
Taking the supremum over all $u$ and $v$ gives
\begin{equation}
    \boxed{
    \operatorname{diam}_u w(\Delta,u)
    \le
    2K\Delta.
    }
    \label{eq:app_selectivity_barrier}
\end{equation}

The centered condition is stronger than the diameter condition. To see this,
consider a family satisfying
\begin{equation}
    w(\Delta,u)
    =
    c+\Delta r(u)
\end{equation}
for some constant $c\neq\frac12$ and bounded function $r$. Its diameter is
$O(\Delta)$, but
\begin{equation}
    \sup_u
    \left|
        w(\Delta,u)-\frac12
    \right|
    =
    \left|
        c-\frac12
    \right|
    +
    O(\Delta),
\end{equation}
which is generically $O(1)$. Thus a shrinking selective range is not enough;
the range must contract around the midpoint.

\subsection{Proof of the Continuous Order Law}
\label{app:proof_order_law}

Assume that
\begin{equation}
    \sup_u
    \left|
        w(\Delta,u)-\frac12
    \right|
    \le
    K\Delta^\alpha
    \label{eq:app_alpha_assumption}
\end{equation}
for some $\alpha\ge0$.

The full defect expansion gives
\begin{align}
    \sup_u
    \norm{
        \bm\tau(\Delta,u)
    }
    &\le
    \Delta^2
    K\Delta^\alpha
    G_T
    +
    C_*\Delta^3
    \\
    &=
    KG_T
    \Delta^{2+\alpha}
    +
    C_*\Delta^3.
    \label{eq:app_alpha_local_bound}
\end{align}
Therefore
\begin{equation}
    \sup_u
    \norm{
        \bm\tau(\Delta,u)
    }
    =
    O\!\left(
        \Delta^{q(\alpha)}
    \right),
    \label{eq:app_alpha_local_order}
\end{equation}
where
\begin{equation}
    q(\alpha)
    =
    \min\{3,2+\alpha\}.
    \label{eq:app_q_alpha}
\end{equation}

For a stable one-step method, a local error of order $q$ produces global order
$q-1$. Hence
\begin{equation}
    p(\alpha)
    =
    q(\alpha)-1
    =
    \boxed{
    \min\{2,1+\alpha\}
    }.
    \label{eq:app_p_alpha}
\end{equation}

This gives three regimes:
\begin{equation}
    p(\alpha)
    =
    1+\alpha,
    \qquad
    0\le\alpha<1,
\end{equation}
and
\begin{equation}
    p(\alpha)
    =
    2,
    \qquad
    \alpha\ge1.
\end{equation}

The value
\begin{equation}
    \alpha=1
\end{equation}
is therefore the first scale at which the cubic remainder becomes dominant
over the gate-induced leading defect.

\subsection{Sharpness of the Order Law}
\label{app:order_law_sharpness}

The upper bound in
\eqref{eq:app_p_alpha} is attained on the affine forcing probe whenever the
gate actually reaches the assumed scale.

Suppose there exists a sequence of selector values $u_\Delta$ and a constant
$c>0$ such that
\begin{equation}
    \left|
        w(\Delta,u_\Delta)-\frac12
    \right|
    \ge
    c\Delta^\alpha
    \label{eq:app_alpha_lower_bound}
\end{equation}
for all sufficiently small $\Delta$.

For the affine probe
\eqref{eq:app_affine_probe}, the defect is exactly
\begin{equation}
    \bm\tau(\Delta,u_\Delta)
    =
    \Delta^2
    \left(
        w(\Delta,u_\Delta)-\frac12
    \right)v.
\end{equation}
Therefore
\begin{equation}
    \norm{
        \bm\tau(\Delta,u_\Delta)
    }
    \ge
    c\norm{v}
    \Delta^{2+\alpha}.
    \label{eq:app_sharp_lower_bound}
\end{equation}

For $0\le\alpha<1$, the exponent
$2+\alpha$ is strictly smaller than $3$, so the gate-induced term dominates
the generic cubic remainder. Hence the local order cannot exceed
$2+\alpha$, and the global order cannot exceed
$1+\alpha$.

At $\alpha\ge1$, the generic cubic remainder becomes the limiting term, so
the maximal global order within the family is two. Thus
\eqref{eq:app_p_alpha} is sharp over the stated problem class.

\subsection{The CPS Gate Attains the Sharp Scale}
\label{app:cps_gate_sharpness}

For the CPS gate,
\begin{equation}
    w(\Delta,u)
    =
    \frac12
    +
    \frac12
    \tanh(\kappa\Delta)\tanh(u).
\end{equation}
Its maximum midpoint departure is
\begin{equation}
    r(\Delta)
    :=
    \sup_u
    \left|
        w(\Delta,u)-\frac12
    \right|
    =
    \frac12\tanh(\kappa\Delta).
    \label{eq:app_cps_radius}
\end{equation}
Using
\begin{equation}
    \tanh(\kappa\Delta)
    =
    \kappa\Delta
    -
    \frac{\kappa^3}{3}\Delta^3
    +
    O(\Delta^5),
\end{equation}
we obtain
\begin{equation}
    r(\Delta)
    =
    \frac{\kappa}{2}\Delta
    -
    \frac{\kappa^3}{6}\Delta^3
    +
    O(\Delta^5).
    \label{eq:app_cps_radius_expansion}
\end{equation}
Therefore
\begin{equation}
    r(\Delta)
    =
    \Theta(\Delta).
\end{equation}

The selectivity diameter is twice this radius:
\begin{equation}
    \operatorname{diam}_u
    w(\Delta,u)
    =
    \tanh(\kappa\Delta)
    =
    \kappa\Delta
    +
    O(\Delta^3).
    \label{eq:app_cps_diameter}
\end{equation}
Thus the CPS gate reaches the maximal asymptotic selectivity scale permitted by
Corollary~\ref{cor:consistency_selectivity_barrier}.

\subsection{Proof of Theorem~\ref{thm:third_order_barrier}}
\label{app:proof_third_order_barrier}

We now prove that the same two-endpoint scalar-gate family cannot uniformly
achieve local order four over a forcing class containing both affine and
quadratic functions.

Set
\begin{equation}
    A(t)=0,
    \qquad
    h(0)=0.
\end{equation}
The numerical rule becomes
\begin{equation}
    h_1
    =
    \Delta
    \left[
        (1-w)f(0)
        +
        wf(\Delta)
    \right].
    \label{eq:app_pure_quadrature_rule}
\end{equation}

First consider
\begin{equation}
    f_1(t)=tv.
\end{equation}
Since
\begin{equation}
    f_1(0)=0,
    \qquad
    f_1(\Delta)=\Delta v,
\end{equation}
the numerical value is
\begin{equation}
    h_{1,\mathrm{num}}
    =
    w\Delta^2v.
    \label{eq:app_linear_num}
\end{equation}
The exact value is
\begin{equation}
    h_{1,\mathrm{exact}}
    =
    \int_0^\Delta tv\,\dd t
    =
    \frac12\Delta^2v.
    \label{eq:app_linear_exact}
\end{equation}
Hence
\begin{equation}
    h_{1,\mathrm{num}}
    -
    h_{1,\mathrm{exact}}
    =
    \Delta^2
    \left(
        w-\frac12
    \right)v.
    \label{eq:app_linear_order4_defect}
\end{equation}

Uniform local error $O(\Delta^4)$ requires
\begin{equation}
    \sup_u
    \left|
        w(\Delta,u)-\frac12
    \right|
    =
    O(\Delta^2).
    \label{eq:app_order4_linear_requirement}
\end{equation}

Now consider
\begin{equation}
    f_2(t)=t^2v.
\end{equation}
Then
\begin{equation}
    f_2(0)=0,
    \qquad
    f_2(\Delta)=\Delta^2v,
\end{equation}
so the numerical rule gives
\begin{equation}
    h_{2,\mathrm{num}}
    =
    w\Delta^3v.
    \label{eq:app_quad_num}
\end{equation}
The exact value is
\begin{equation}
    h_{2,\mathrm{exact}}
    =
    \int_0^\Delta t^2v\,\dd t
    =
    \frac13\Delta^3v.
    \label{eq:app_quad_exact}
\end{equation}
Thus
\begin{equation}
    h_{2,\mathrm{num}}
    -
    h_{2,\mathrm{exact}}
    =
    \Delta^3
    \left(
        w-\frac13
    \right)v.
    \label{eq:app_quad_order4_defect}
\end{equation}

Uniform local error $O(\Delta^4)$ therefore requires
\begin{equation}
    \sup_u
    \left|
        w(\Delta,u)-\frac13
    \right|
    =
    O(\Delta).
    \label{eq:app_order4_quad_requirement}
\end{equation}

The requirements
\eqref{eq:app_order4_linear_requirement} and
\eqref{eq:app_order4_quad_requirement} are incompatible. The first gives
\begin{equation}
    w(\Delta,u)
    =
    \frac12
    +
    O(\Delta^2)
\end{equation}
uniformly over the selector, whereas the second requires
\begin{equation}
    w(\Delta,u)
    =
    \frac13
    +
    O(\Delta)
\end{equation}
uniformly over the same selector.

Subtracting the two relations would imply
\begin{equation}
    \frac16
    =
    O(\Delta),
\end{equation}
which is impossible as $\Delta\to0$.

Therefore no scalar gate using only the two forcing endpoints can provide
uniform local fourth-order accuracy over a class containing both
$f(t)=tv$ and $f(t)=t^2v$. This proves
Theorem~\ref{thm:third_order_barrier}.

\subsection{Scheme-Level and Architecture-Level Necessity}
\label{app:scheme_architecture_scope}

The necessity result in
Theorem~\ref{thm:iff_consistency_envelope} is formulated for the numerical
scheme. The selector $u$ is treated as an admissible free variable, and the
problem class is assumed to contain the affine probe.

For a concrete neural architecture, suppose the learned parameterization
induces a realizable set
\begin{equation}
    \mathcal R_\Delta
    =
    \left\{
        \bigl(
            A,
            \bm f,
            u
        \bigr)
        :
        \text{realizable by the architecture at resolution }\Delta
    \right\}.
\end{equation}
The scheme-level necessity transfers to the architecture whenever
$\mathcal R_\Delta$ contains local realizations of the probe together with the
selector values used in the supremum.

If the architecture constrains $A$, $\bm f$, and $u$ so strongly that these
combinations cannot occur, the abstract necessity theorem may be conservative
for that restricted manifold. The sufficient direction does not require such
a realizability assumption. Any gate satisfying
\begin{equation}
    \sup_u
    \left|
        w(\Delta,u)-\frac12
    \right|
    \le
    K\Delta
\end{equation}
inherits the cubic local-defect bound uniformly over every realizable
subclass.

This is why \CPSMamba\ uses a gate that satisfies the consistency envelope by
construction rather than relying on the learned parameter manifold to avoid
inconsistent selector values.

% ================================================================
% D. GLOBAL, NONUNIFORM, AND LONG-HORIZON ERROR PROOFS
% ================================================================

\section{Global, Nonuniform, and Long-Horizon Error Proofs}
\label{app:global_error_proofs}

This appendix proves the global convergence results stated in
Section~\ref{sec:cpsd}. We first propagate the local defect over a finite
horizon, then treat nonuniform meshes and stable long-horizon dynamics. We
finish with the autoregressive perturbation and greedy-decoding results.

\subsection{Error Recursion for the Shared-Gate Scheme}
\label{app:error_recursion}

Let
\begin{equation}
    \bm e_n
    =
    \bm h_n-\bm h(t_n)
\end{equation}
denote the global state error. For the numerical recurrence
\begin{equation}
    \bm h_n
    =
    E_n^w\bm h_{n-1}
    +
    \Delta_n
    \left[
        (1-w_n)E_n^w\bm f_{n-1}
        +
        w_n\bm f_n
    \right],
\end{equation}
define the local defect by
\begin{equation}
    \bm\tau_n
    =
    \Psi_n^w
    \left(
        \bm h(t_{n-1})
    \right)
    -
    \bm h(t_n).
    \label{eq:app_tau_global}
\end{equation}

Because the one-step map is affine in the incoming hidden state,
\begin{align}
    \bm e_n
    &=
    \Psi_n^w(\bm h_{n-1})
    -
    \bm h(t_n)
    \\
    &=
    \Psi_n^w(\bm h_{n-1})
    -
    \Psi_n^w(\bm h(t_{n-1}))
    +
    \bm\tau_n
    \\
    &=
    E_n^w\bm e_{n-1}
    +
    \bm\tau_n.
    \label{eq:app_error_recursion}
\end{align}

Under Assumption~\ref{assump:cellwise_regularity},
\begin{equation}
    \norm{A_n^w}
    \le
    M_0,
\end{equation}
since $A_n^w$ is a convex combination of the two endpoint generators.
Therefore
\begin{equation}
    \norm{E_n^w}
    =
    \norm{
        e^{\Delta_n A_n^w}
    }
    \le
    e^{M_0\Delta_n}.
    \label{eq:app_En_stability}
\end{equation}

Taking norms in \eqref{eq:app_error_recursion} gives
\begin{equation}
    \norm{\bm e_n}
    \le
    e^{M_0\Delta_n}
    \norm{\bm e_{n-1}}
    +
    \norm{\bm\tau_n}.
    \label{eq:app_error_norm_recursion}
\end{equation}

\subsection{Proof of Theorem~\ref{thm:cpsd_global_second_order}}
\label{app:proof_global_second_order}

For \CPSD, Corollary~\ref{cor:cpsd_local_order} and
\eqref{eq:cps_local_constant} give
\begin{equation}
    \norm{\bm\tau_n}
    \le
    C_{\mathrm{loc}}\Delta_n^3,
    \qquad
    C_{\mathrm{loc}}
    =
    \frac{\kappa}{2}G_T+C_*.
    \label{eq:app_cps_local_bound_again}
\end{equation}

Iterating \eqref{eq:app_error_recursion} yields
\begin{equation}
    \bm e_n
    =
    E_n^wE_{n-1}^w\cdots E_1^w\bm e_0
    +
    \sum_{j=1}^{n}
    E_n^wE_{n-1}^w\cdots E_{j+1}^w
    \bm\tau_j,
    \label{eq:app_error_unrolled}
\end{equation}
where the empty product for $j=n$ is the identity.

Using \eqref{eq:app_En_stability},
\begin{equation}
    \norm{
        E_n^wE_{n-1}^w\cdots E_j^w
    }
    \le
    \exp
    \left(
        M_0
        \sum_{k=j}^{n}\Delta_k
    \right)
    \le
    e^{M_0T}.
    \label{eq:app_product_finite_horizon}
\end{equation}
Hence
\begin{align}
    \norm{\bm e_n}
    &\le
    e^{M_0T}
    \norm{\bm e_0}
    +
    e^{M_0T}
    \sum_{j=1}^{n}
    \norm{\bm\tau_j}
    \\
    &\le
    e^{M_0T}
    \norm{\bm e_0}
    +
    e^{M_0T}
    C_{\mathrm{loc}}
    \sum_{j=1}^{n}
    \Delta_j^3.
    \label{eq:app_global_before_mesh}
\end{align}

For every nonuniform mesh,
\begin{equation}
    \Delta_j^3
    \le
    \Delta_{\max}^2\Delta_j,
\end{equation}
so
\begin{equation}
    \sum_{j=1}^{n}
    \Delta_j^3
    \le
    \Delta_{\max}^2
    \sum_{j=1}^{n}
    \Delta_j
    \le
    T\Delta_{\max}^2.
    \label{eq:app_global_nonuniform_sum}
\end{equation}
Therefore
\begin{equation}
    \boxed{
    \norm{\bm e_n}
    \le
    e^{M_0T}
    \norm{\bm e_0}
    +
    e^{M_0T}
    T
    C_{\mathrm{loc}}
    \Delta_{\max}^2
    }.
    \label{eq:app_global_final}
\end{equation}

Taking the maximum over $n$ proves
Theorem~\ref{thm:cpsd_global_second_order}.

If the numerical and exact initial states agree,
\begin{equation}
    \bm e_0=0,
\end{equation}
then
\begin{equation}
    \max_n\norm{\bm e_n}
    \le
    e^{M_0T}
    T
    C_{\mathrm{loc}}
    \Delta_{\max}^2,
\end{equation}
which establishes global second-order convergence.
The mesh inequality $\sum_n\Delta_n^3\le T\Delta_{\max}^2$ does not require a bound on $\Delta_{\max}/\Delta_{\min}$.

\subsection{Stable Propagators}
\label{app:stable_propagator_proof}

The finite-horizon estimate
\eqref{eq:app_global_final} uses
$e^{M_0T}$ and is intentionally general. For a stable system, a sharper bound
is obtained by retaining the decay of the numerical propagator.

Define
\begin{equation}
    P_{n:j}
    =
    E_n^w
    E_{n-1}^w
    \cdots
    E_j^w,
    \qquad
    1\le j\le n.
    \label{eq:app_P_definition}
\end{equation}
For convenience, let
\begin{equation}
    P_{n:n+1}=I.
\end{equation}

Assumption~\ref{assump:stable_propagator} states that
\begin{equation}
    \norm{P_{n:j}}
    \le
    K
    e^{-\gamma(t_n-t_{j-1})}.
    \label{eq:app_stable_prop_again}
\end{equation}

Using \eqref{eq:app_error_unrolled},
\begin{equation}
    \bm e_n
    =
    P_{n:1}\bm e_0
    +
    \sum_{j=1}^{n}
    P_{n:j+1}\bm\tau_j.
    \label{eq:app_stable_error_unrolled}
\end{equation}
The initial perturbation satisfies
\begin{equation}
    \norm{P_{n:1}\bm e_0}
    \le
    K
    e^{-\gamma t_n}
    \norm{\bm e_0}.
    \label{eq:app_initial_decay}
\end{equation}

For $j<n$,
\begin{equation}
    \norm{P_{n:j+1}}
    \le
    K
    e^{-\gamma(t_n-t_j)}.
    \end{equation}
The same bound also holds for $j=n$ because
$P_{n:n+1}=I$ and $K\ge1$.

Therefore
\begin{align}
    \norm{\bm e_n}
    &\le
    K
    e^{-\gamma t_n}
    \norm{\bm e_0}
    \nonumber\\
    &\quad+
    K
    C_{\mathrm{loc}}
    \sum_{j=1}^{n}
    e^{-\gamma(t_n-t_j)}
    \Delta_j^3.
    \label{eq:app_stable_error_sum}
\end{align}

Since
\begin{equation}
    \Delta_j^3
    \le
    \Delta_{\max}^2\Delta_j,
\end{equation}
we have
\begin{equation}
    \sum_{j=1}^{n}
    e^{-\gamma(t_n-t_j)}
    \Delta_j^3
    \le
    \Delta_{\max}^2
    \sum_{j=1}^{n}
    e^{-\gamma(t_n-t_j)}
    \Delta_j.
    \label{eq:app_stable_reduce}
\end{equation}

The final weighted sum obeys
\begin{equation}
    \sum_{j=1}^{n}
    e^{-\gamma(t_n-t_j)}
    \Delta_j
    \le
    \frac{1}{\gamma}
    +
    \Delta_{\max}.
    \label{eq:app_weighted_sum_bound}
\end{equation}
Substituting this into
\eqref{eq:app_stable_error_sum} yields
\begin{align}
    \norm{\bm e_n}
    &\le
    K
    e^{-\gamma t_n}
    \norm{\bm e_0}
    \nonumber\\
    &\quad+
    K
    C_{\mathrm{loc}}
    \left(
        \frac{1}{\gamma}
        +
        \Delta_{\max}
    \right)
    \Delta_{\max}^2.
    \label{eq:app_long_horizon_final}
\end{align}
This proves
Theorem~\ref{thm:long_horizon_error}.

The important difference from
\eqref{eq:app_global_final} is that the second term in
\eqref{eq:app_long_horizon_final} does not contain an exponentially growing
factor in $T$.

\subsection{A Sufficient Dissipativity Condition}
\label{app:dissipative_corollary}

Assumption~\ref{assump:stable_propagator} is stated directly in terms of the
discrete propagator because this is the property required by the proof. A
simple sufficient condition can be obtained from dissipativity.

Suppose, for example, that the interpolated generators satisfy
\begin{equation}
    \frac{
        A_n^{\mathrm{CPS}}
        +
        \left(
            A_n^{\mathrm{CPS}}
        \right)^\ast
    }{2}
    \preceq
    -\gamma I
    \label{eq:app_dissipative_condition}
\end{equation}
for every $n$ and some $\gamma>0$. Then
\begin{equation}
    \norm{
        e^{\Delta_n A_n^{\mathrm{CPS}}}
    }
    \le
    e^{-\gamma\Delta_n},
\end{equation}
and consequently
\begin{equation}
    \norm{P_{n:j}}
    \le
    e^{-\gamma(t_n-t_{j-1})}.
\end{equation}
Thus Assumption~\ref{assump:stable_propagator} holds with $K=1$.

This condition is sufficient but not necessary. Stable propagator bounds may
also hold for nonnormal or rotating dynamics that are not covered by a
pointwise Hermitian dissipativity condition.

\subsection{Autoregressive Perturbation Bound}
\label{app:autoregressive_proof}
\label{subsec:autoregressive_perturbations}

If the complete autoregressive one-step map is Lipschitz with factor
$(1+L\Delta_n)$ and the local defect is $O(\Delta_n^3)$, a discrete Gronwall
argument gives
\begin{equation}
    \max_n\norm{\bm e_n}
    \le
    e^{LT}
    \left(
        \norm{\bm e_0}
        +
        CT\Delta_{\max}^2
    \right).
    \label{eq:autoregressive_global_error}
\end{equation}
We now prove this bound. Let the exact autoregressive evolution
and its discretized counterpart satisfy
\begin{equation}
    \bm e_n
    =
    \widehat{\Psi}_n(\widehat{\bm h}_{n-1})
    -
    \Psi_n(\bm h(t_{n-1})),
\end{equation}
and suppose the effective one-step map is Lipschitz:
\begin{equation}
    \norm{
        \widehat{\Psi}_n(\bm x)
        -
        \widehat{\Psi}_n(\bm y)
    }
    \le
    (1+L\Delta_n)
    \norm{\bm x-\bm y}.
    \label{eq:app_ar_lipschitz}
\end{equation}
Assume also that the one-step consistency defect satisfies
\begin{equation}
    \norm{\bm\tau_n}
    \le
    C\Delta_n^3.
    \label{eq:app_ar_tau}
\end{equation}

Then
\begin{equation}
    \norm{\bm e_n}
    \le
    (1+L\Delta_n)
    \norm{\bm e_{n-1}}
    +
    C\Delta_n^3.
    \label{eq:app_ar_recursion}
\end{equation}

Iterating,
\begin{align}
    \norm{\bm e_n}
    &\le
    \left[
        \prod_{k=1}^{n}
        (1+L\Delta_k)
    \right]
    \norm{\bm e_0}
    \nonumber\\
    &\quad+
    C
    \sum_{j=1}^{n}
    \left[
        \prod_{k=j+1}^{n}
        (1+L\Delta_k)
    \right]
    \Delta_j^3.
    \label{eq:app_ar_unrolled}
\end{align}

Using
\begin{equation}
    1+x\le e^x,
\end{equation}
we obtain
\begin{equation}
    \prod_{k=j+1}^{n}
    (1+L\Delta_k)
    \le
    e^{L(t_n-t_j)}
    \le
    e^{LT}.
\end{equation}
Hence
\begin{align}
    \norm{\bm e_n}
    &\le
    e^{LT}
    \norm{\bm e_0}
    +
    Ce^{LT}
    \sum_{j=1}^{n}
    \Delta_j^3
    \\
    &\le
    e^{LT}
    \left(
        \norm{\bm e_0}
        +
        CT\Delta_{\max}^2
    \right).
    \label{eq:app_ar_final}
\end{align}

Taking the maximum over $n$ proves
\eqref{eq:autoregressive_global_error}.

\subsection{Greedy-Decoding Margin Stability}
\label{app:greedy_margin_proof}

Let
\begin{equation}
    \bm \ell(\bm h)
    \in
    \R^V
\end{equation}
denote the vector of logits over a vocabulary of size $V$. Assume
\begin{equation}
    \norm{
        \bm\ell(\bm x)
        -
        \bm\ell(\bm y)
    }_\infty
    \le
    L_\ell
    \norm{\bm x-\bm y}.
    \label{eq:app_logit_lipschitz}
\end{equation}

At step $n$, let $a_n$ be the exact greedy token and define the exact margin
\begin{equation}
    m_n
    =
    \ell_{a_n}(\bm h_n^\star)
    -
    \max_{b\neq a_n}
    \ell_b(\bm h_n^\star).
    \label{eq:app_margin}
\end{equation}

If the hidden-state perturbation is $\bm e_n$, then every logit changes by at
most
\begin{equation}
    L_\ell\norm{\bm e_n}.
\end{equation}
Therefore
\begin{align}
    \ell_{a_n}(\bm h_n^\star+\bm e_n)
    &\ge
    \ell_{a_n}(\bm h_n^\star)
    -
    L_\ell\norm{\bm e_n},
\end{align}
while for every competing token $b$,
\begin{align}
    \ell_b(\bm h_n^\star+\bm e_n)
    &\le
    \ell_b(\bm h_n^\star)
    +
    L_\ell\norm{\bm e_n}.
\end{align}

Thus
\begin{align}
    &\ell_{a_n}(\bm h_n^\star+\bm e_n)
    -
    \max_{b\neq a_n}
    \ell_b(\bm h_n^\star+\bm e_n)
    \nonumber\\
    &\ge
    m_n
    -
    2L_\ell\norm{\bm e_n}.
    \label{eq:app_margin_perturbed}
\end{align}

If
\begin{equation}
    \boxed{
    m_n
    >
    2L_\ell\norm{\bm e_n}
    },
    \label{eq:app_margin_condition_final}
\end{equation}
the perturbed margin remains positive, so the greedy token is unchanged.

If this condition holds at every preceding step, the generated greedy prefix
remains identical, so the same argument can be applied recursively along the
sequence.

The argument does not extend to pathwise equality under stochastic sampling,
because an arbitrarily small change in a categorical distribution can lead to
a different sampled token and therefore a different future context.

% ================================================================
% E. LIMITATIONS OF ENDPOINT INFORMATION: UNRESOLVED JUMPS
% ================================================================

\section{Unresolved Jumps and the Endpoint Information Barrier}
\label{app:jump_barrier}

The main consistency theory assumes that nonsmooth changes in the coefficient
paths are resolved by the temporal grid. We now show why this condition is
necessary. If a jump occurs at an unknown location strictly inside a cell,
endpoint values alone do not contain enough information to recover the
within-cell evolution uniformly.

This limitation is independent of the particular CPS construction. It applies
to any numerical rule that observes only the two temporal endpoints.

\subsection{A Scalar Jump Model}
\label{app:scalar_jump_model}

Consider the scalar system
\begin{equation}
    \dot h(t)
    =
    f(t),
    \qquad
    h(0)=0,
    \label{eq:jump_scalar_system}
\end{equation}
on a single cell
\begin{equation}
    [0,\Delta].
\end{equation}

Let the forcing contain one interior jump:
\begin{equation}
    f_\theta(t)
    =
    \begin{cases}
        a, & 0\le t<\theta\Delta,\\[3pt]
        b, & \theta\Delta\le t\le\Delta,
    \end{cases}
    \qquad
    0<\theta<1,
    \label{eq:jump_forcing}
\end{equation}
where $a\neq b$.

The exact one-step solution is
\begin{align}
    h_\theta(\Delta)
    &=
    \int_0^\Delta
    f_\theta(s)\,\dd s
    \\
    &=
    \theta\Delta a
    +
    (1-\theta)\Delta b.
    \label{eq:jump_exact_solution}
\end{align}

The endpoint observations are
\begin{equation}
    f_\theta(0)=a,
    \qquad
    f_\theta(\Delta)=b,
    \label{eq:jump_endpoint_values}
\end{equation}
and these values do not reveal the jump location $\theta$.

\subsection{Endpoint Rules Cannot Recover the Jump Location}
\label{app:jump_impossibility}

Consider any deterministic one-step endpoint rule of the form
\begin{equation}
    \widehat h(\Delta)
    =
    \mathcal Q_\Delta
    \left(
        f(0),
        f(\Delta)
    \right),
    \label{eq:general_endpoint_rule}
\end{equation}
where $\mathcal Q_\Delta$ may depend arbitrarily on $\Delta$ but has no access
to an interior observation or to the jump location.

\begin{theorem}[Endpoint information barrier]
\label{thm:jump_information_barrier}
Let the problem class contain
\eqref{eq:jump_forcing} for at least two distinct jump locations
$\theta_1\neq\theta_2$ with the same endpoint values $a$ and $b$.
Then no endpoint-only rule
\eqref{eq:general_endpoint_rule} can approximate both systems with
$o(\Delta)$ one-step error uniformly as $\Delta\to0$.
\end{theorem}

\begin{proof}
For $\theta_1\neq\theta_2$, the two systems have identical observed endpoint
data:
\begin{equation}
    f_{\theta_1}(0)
    =
    f_{\theta_2}(0)
    =
    a,
\end{equation}
and
\begin{equation}
    f_{\theta_1}(\Delta)
    =
    f_{\theta_2}(\Delta)
    =
    b.
\end{equation}
Therefore an endpoint-only rule must return the same numerical value for both
systems:
\begin{equation}
    \widehat h_{\theta_1}(\Delta)
    =
    \widehat h_{\theta_2}(\Delta).
    \label{eq:jump_same_prediction}
\end{equation}

The exact values differ by
\begin{align}
    h_{\theta_1}(\Delta)
    -
    h_{\theta_2}(\Delta)
    &=
    (\theta_1-\theta_2)
    \Delta
    (a-b).
    \label{eq:jump_exact_difference}
\end{align}
Hence
\begin{equation}
    \left|
        h_{\theta_1}(\Delta)
        -
        h_{\theta_2}(\Delta)
    \right|
    =
    |\theta_1-\theta_2|
    |a-b|
    \Delta.
    \label{eq:jump_gap}
\end{equation}

By the triangle inequality,
\begin{align}
    &
    \left|
        h_{\theta_1}(\Delta)
        -
        \widehat h(\Delta)
    \right|
    +
    \left|
        h_{\theta_2}(\Delta)
        -
        \widehat h(\Delta)
    \right|
    \nonumber\\
    &\qquad\ge
    \left|
        h_{\theta_1}(\Delta)
        -
        h_{\theta_2}(\Delta)
    \right|.
\end{align}
Therefore at least one of the two systems must satisfy
\begin{equation}
    \left|
        h_{\theta_i}(\Delta)
        -
        \widehat h(\Delta)
    \right|
    \ge
    \frac12
    |\theta_1-\theta_2|
    |a-b|
    \Delta.
    \label{eq:jump_lower_bound}
\end{equation}

The worst-case local error is consequently
\begin{equation}
    \Omega(\Delta),
\end{equation}
so it cannot be $o(\Delta)$ uniformly over the class.
\end{proof}

The theorem does not depend on a particular quadrature formula. The failure
comes from indistinguishability: different continuous trajectories generate
the same endpoint observations.

\subsection{Implication for Two-Endpoint Selective SSMs}
\label{app:jump_ssm_implication}

The same information limitation appears in a state space recurrence.

Consider
\begin{equation}
    \dot{\bm h}(t)
    =
    A(t)\bm h(t)
    +
    \bm f(t).
\end{equation}
Suppose two coefficient paths agree at
$t_{n-1}$ and $t_n$ but differ through an unresolved interior jump. A
two-endpoint recurrence observes only
\begin{equation}
    A_{n-1},
    \quad
    A_n,
    \quad
    \bm f_{n-1},
    \quad
    \bm f_n.
\end{equation}
If the interior paths produce different exact propagators or forcing
integrals, the numerical method cannot distinguish them from endpoint
information alone.

Therefore the smooth second-order result for \CPSD\ should be interpreted as
a resolved-grid theorem. If a discontinuity is known and the grid is split at
its location, each side of the jump again satisfies the cellwise regularity
condition and the smooth theory can be applied separately.

For the jump forcing \eqref{eq:jump_forcing}, the midpoint rule
$h_{\mathrm{mid}}(\Delta)=\tfrac{\Delta}{2}(a+b)$ has error
$\Delta(\tfrac12-\theta)(a-b)$. The isolated cancellation at
$\theta=\tfrac12$ is therefore exact, but it is not high-order behavior
over unknown jump locations. A selective weight $w$ would recover the
integral only if $w=1-\theta$, which cannot be inferred from the two
endpoints. If the jump location is known and placed on the grid, each
adjacent cell again satisfies Assumption~\ref{assump:cellwise_regularity}.

% ================================================================
% F. ADDITIONAL NUMERICAL RESULTS
% ================================================================

\section{Additional Numerical Results}
\label{app:numerical_additional}

This appendix provides numerical results that complement
Section~\ref{sec:numerical}. The main text focuses on the global convergence
order, the consistency--selectivity barrier, and representative trajectories.
Here we report direct local-defect validation, nonuniform-grid experiments,
parameter sensitivity, random stable matrix systems, the effect of the
selectivity scale $\kappa$, and the unresolved-jump experiment.

\subsection{Local Defect and Leading-Term Validation}
\label{app:local_defect_numerics}

Theorem~\ref{thm:full_leading_defect} predicts the local expansion
\begin{equation}
    \bm\tau_n
    =
    \Delta_n^2
    \left(
        w_n-\frac12
    \right)
    \bm G(t_{n-1})
    +
    O(\Delta_n^3).
    \label{eq:app_num_defect_prediction}
\end{equation}
A direct test therefore has two parts. First, a second-order global method
should exhibit a cubic local defect. Second, after subtracting the predicted
leading term, the remaining residual should also scale cubically.

\begin{figure}[t]
    \centering
    \includegraphics[width=\textwidth]
    {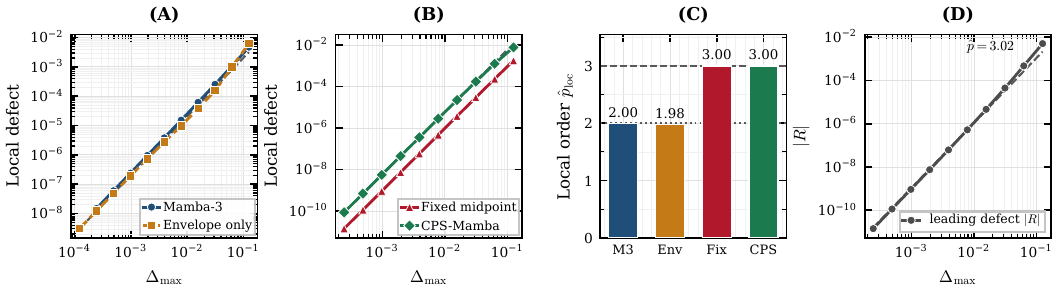}
    \caption{
    Local-defect validation. The measured one-step errors agree with the local
    orders predicted by the full-recurrence analysis. Fixed midpoint and
    \CPSMamba\ exhibit approximately cubic local error. After subtracting
    $\Delta^2(w-\frac12)\bm G(t)$ from the measured defect, the remaining
    residual also scales as $O(\Delta^3)$, confirming the expansion in
    Theorem~\ref{thm:full_leading_defect}.
    }
    \label{fig:app_local_defect}
\end{figure}

Figure~\ref{fig:app_local_defect} reports these checks.

Across the principal test systems, the local slopes for Fixed midpoint are
approximately $2.9994$, $2.9994$, and $2.9997$, while those for
\CPSMamba\ are $2.9982$, $2.9978$, and $2.9988$.

More directly, define the residual
\begin{equation}
    \bm r_n
    =
    \bm\tau_n
    -
    \Delta_n^2
    \left(
        w_n-\frac12
    \right)
    \bm G(t_{n-1}).
    \label{eq:app_num_defect_residual}
\end{equation}
The measured slopes of $\norm{\bm r_n}$ are approximately $3.018$, $2.999$,
and $3.004$. These values provide a direct numerical check of both the
coefficient and the order of the remainder in
\eqref{eq:full_leading_defect}.

\subsection{Nonuniform Temporal Grids}
\label{app:nonuniform_numerics}

\begin{figure}[t]
    \centering
    \includegraphics[width=\textwidth]
    {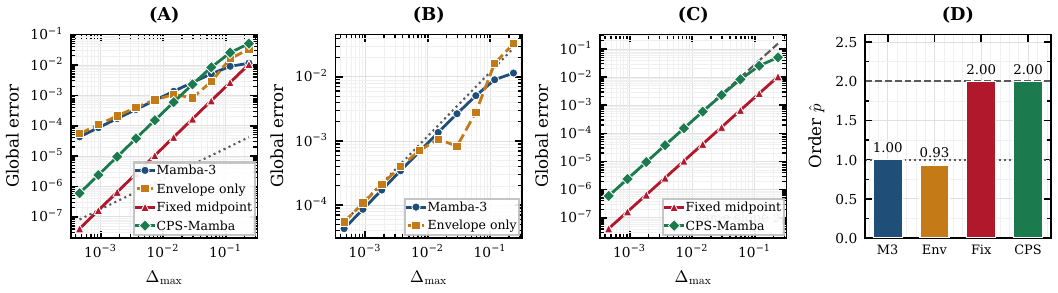}
    \caption{
    Convergence on strongly nonuniform temporal grids. The mesh alternates
    between large and small cells with a step-size ratio of approximately
    $16{:}1$. The first-order methods remain near order one, while
    \CPSMamba\ retains second-order convergence. This agrees with the
    $\Delta_{\max}$ bound in
    Theorem~\ref{thm:cpsd_global_second_order}.
    }
    \label{fig:app_nonuniform_grid}
\end{figure}

The global proof in Appendix~\ref{app:global_error_proofs} depends on the mesh
only through $\Delta_{\max}$. To test this feature independently of a uniform
refinement sequence, we use alternating temporal cells whose large and small
steps differ by a factor of approximately $16$.
Figure~\ref{fig:app_nonuniform_grid} shows the resulting convergence curves.

The empirical order of \CPSMamba\ is approximately
\begin{equation}
    \widehat p_{\mathrm{CPS}}
    =
    1.996.
\end{equation}
Thus the second-order rate is not an artifact of uniform temporal refinement.

\subsection{Sensitivity to Temporal Variation}
\label{app:parameter_sensitivity_numerics}

The main convergence experiments fix the underlying continuous system while
refining the temporal mesh. We next vary the dynamics themselves while keeping
the exact manufactured trajectory fixed.

For the amplitude experiment, the generator is written as
\begin{equation}
    A(t;a)
    =
    A_0+aA_1g(t),
    \label{eq:app_amplitude_family}
\end{equation}
where $a$ changes the strength of the time-varying component. The forcing is
reconstructed as
\begin{equation}
    \bm f(t;a)
    =
    \dot{\bm h}^{\star}(t)
    -
    A(t;a)\bm h^{\star}(t),
\end{equation}
so every value of $a$ has the same exact state trajectory.

The frequency experiment is constructed similarly by varying the temporal
frequency of the oscillatory component of the generator while preserving
$\bm h^\star(t)$.

\begin{figure}[t]
    \centering
    \includegraphics[width=\textwidth]
    {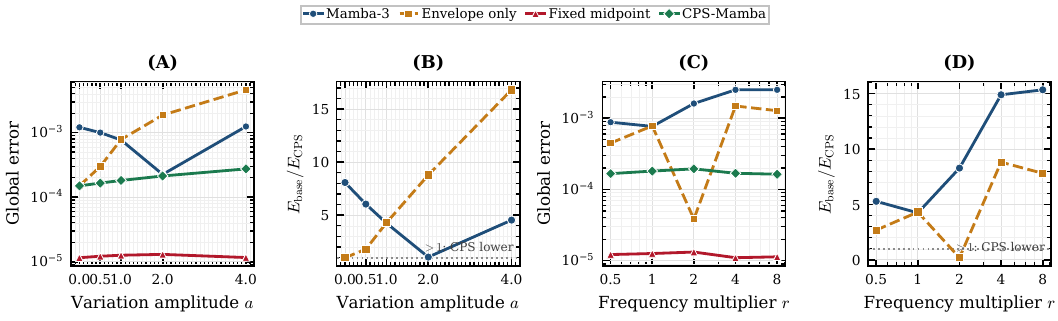}
    \caption{
    Sensitivity to temporal variation in the continuous dynamics.
    The left column reports absolute global error as the amplitude and
    oscillation frequency of the time-varying generator are changed.
    The right column reports error ratios relative to \CPSMamba.
    The finite-resolution error constants vary nonmonotonically and can exhibit
    cancellation at isolated parameter values. The asymptotic separation in
    convergence order nevertheless remains stable across the tested regimes.
    }
    \label{fig:app_parameter_sensitivity}
\end{figure}

Figure~\ref{fig:app_parameter_sensitivity} reports the resulting errors.

For the amplitude extremes, the estimated Mamba-3 orders are approximately
$0.995$ and $1.011$, while \CPSMamba\ gives $1.982$ and $1.989$. For the
corresponding frequency extremes, Mamba-3 gives $0.991$ and $1.010$, and
\CPSMamba\ gives $1.983$ and $1.984$.
The parameter sweeps also illustrate why convergence order and finite-step
error should be distinguished. At some parameter values, partial cancellation
makes the first-order and second-order errors unusually close. At higher
oscillation frequencies, the error of Mamba-3 can instead exceed that of
\CPSMamba\ by more than an order of magnitude at the same temporal
resolution. Neither behavior changes the asymptotic order of the schemes.

\subsection{Random Stable Matrix Systems}
\label{app:random_matrix_systems}

To verify that the observed convergence pattern does not depend on a small
number of hand-designed examples, we additionally evaluate the methods on
$50$ randomly generated stable matrix systems.

Each system uses a smooth time-varying matrix generator and a manufactured
forcing term so that the exact solution remains available. The systems include
matrix interactions that are not restricted to the scalar or commuting cases
used for the simplest analytical illustrations.

Across this collection, the same qualitative ordering persists. The
right-endpoint Mamba-3 family displays first-order convergence, while Fixed
midpoint and \CPSMamba\ display second-order convergence. No additional
assumption of simultaneous diagonalizability is needed for the observed
behavior.

These experiments support the interpretation that the leading transition
defect is a generic feature of time-varying matrix dynamics rather than an
artifact of a particular scalar construction.

\subsection{The Role of the Selectivity Scale \texorpdfstring{$\kappa$}{kappa}}
\label{app:kappa_sweep}

The parameter $\kappa$ controls the finite-resolution radius of the CPS gate:
\begin{equation}
    r(\Delta)
    =
    \sup_u
    \left|
        w(\Delta,u)-\frac12
    \right|
    =
    \frac12\tanh(\kappa\Delta).
\end{equation}
For small $\Delta$,
\begin{equation}
    r(\Delta)
    =
    \frac{\kappa}{2}\Delta
    +
    O(\Delta^3).
\end{equation}
Increasing $\kappa$ therefore increases finite-step selectivity while
preserving the same second-order asymptotic rate for every fixed finite
$\kappa$.

The local error bound derived in
\eqref{eq:cps_local_constant} predicts that the cubic error constant should
increase approximately linearly with $\kappa$:
\begin{equation}
    C_{\mathrm{loc}}
    =
    \frac{\kappa}{2}G_T+C_*.
    \label{eq:app_kappa_theory}
\end{equation}

The numerical sweep closely follows this prediction. The measured cubic local
constant is well approximated by
\begin{equation}
    C_{\mathrm{loc}}^{(3)}
    \approx
    0.296
    +
    0.467\,\kappa,
    \label{eq:app_kappa_fit}
\end{equation}
with $R^2\approx 0.999998$.
This result exposes the finite-resolution tradeoff directly. Larger
$\kappa$ permits greater endpoint selectivity but increases the leading
second-order error constant. It does not change the convergence order because
the midpoint displacement remains proportional to $\Delta$.

The calibration rule
\begin{equation}
    \kappa
    =
    \frac{
        \operatorname{artanh}(2\rho_{\mathrm{ref}})
    }{
        \Delta_{\mathrm{ref}}
    }
\end{equation}
therefore provides a direct way to specify the desired finite-resolution
selectivity without tuning $\kappa$ by observed numerical accuracy.

\subsection{Unresolved Interior Jumps}
\label{app:jump_numerics}

We also test the information barrier from
Appendix~\ref{app:jump_barrier}. The forcing contains a single jump at
relative position
\begin{equation}
    \theta\in(0,1)
\end{equation}
inside a temporal cell, while the numerical methods observe only the two
endpoint values.

For off-center jumps, the error remains governed by the unresolved location
of the discontinuity and does not exhibit the smooth second-order behavior.
This agrees with
Theorem~\ref{thm:jump_information_barrier}.

The case
\begin{equation}
    \theta=\frac12
\end{equation}
is exceptional. For a symmetric jump, a centered endpoint rule can integrate
the cell exactly, producing a cancellation that is absent for nearby jump
locations. We therefore treat this point as a symmetry case rather than
evidence of high-order convergence on discontinuous problems.

The experiment confirms the distinction made in the theory. \CPSMamba\
repairs the smooth full-recurrence defect, but no endpoint method can recover
unobserved interior information uniformly.

% ================================================================
% G. LANGUAGE MODELING DETAILS
% ================================================================

\section{Language Modeling Details}
\label{app:lm_details}

This appendix documents the final language-modeling experiments used in
Section~\ref{sec:language_modeling}. Only the corrected and fully calibrated
training pipeline is included here. Earlier diagnostic runs obtained with an
incorrect model wrapper or invalid initialization are excluded from the paper
results.

\subsection{Model Scale and Training Budget}
\label{app:lm_scale}

All four compared models contain $78{,}245{,}888$ trainable parameters
(approximately $78.25$M). Each run is trained for $100$M tokens. The same
tokenizer, data ordering, optimization schedule, batch construction,
validation procedure, and model wrapper are used for Mamba-3, Envelope only,
Fixed midpoint, and \CPSMamba. The four methods differ only in the
state-space discretization used inside the Mamba block.

Training uses the FineWeb-Edu $10$BT sample
(\texttt{HuggingFaceFW/fineweb-edu}, configuration \texttt{sample-10BT}).
Documents are assigned by a SHA-256 hash of the document identifier to a
$98$/$1$/$1$ train/validation/test split. The tokenizer is the GPT-2
tokenizer. The architecture uses width $512$, $16$ layers, state
dimension $64$, head dimension $64$, expansion factor $2$, and sequence
length $1024$. Optimization uses AdamW with learning rate
$3\times 10^{-4}$, $\beta=(0.9,0.95)$, weight decay $0.1$, a
token-based cosine schedule with $2\%$ warmup, and gradient clipping at
norm $1.0$. Each optimization step uses a batch of $8$ sequences
($8192$ tokens). The model body is executed under BF16 autocast.

\subsection{Corrected Model Initialization}
\label{app:lm_initialization}

The final experiments use a corrected language-model wrapper whose
initialization is consistent with standard decoder-only language modeling.

Token embeddings are initialized with standard deviation approximately $0.02$.
A final RMS normalization layer is applied before the output projection, and
the residual projections use the same depth-aware scaling convention across
all compared methods. The initialization specific to the Mamba state-space
parameters is preserved. In particular, the time-step and state-generator
initialization are not overwritten by the generic language-model initialization.
The corrected model starts with a validation loss close to the uniform-token
baseline. With vocabulary size $V=50{,}257$, the uniform predictive NLL is
$\log V\approx 10.8249$. The calibrated wrapper gives an initial NLL of
approximately $10.918$, with an initial logit standard deviation of
approximately $0.453$.

Results obtained under an earlier wrapper with severely mis-scaled initial
logits are not used in the paper.

\subsection{Methods}
\label{app:lm_method_details}

The methods are implemented as follows.

\paragraph{Mamba-3.}
The reference method uses the released Mamba-3 exponential-trapezoidal block
\citep{lahoti2026mamba3}. The state transition uses the right-endpoint
generator and the learned endpoint selector from the original recurrence.

\paragraph{Envelope only.}
The forcing selector is restricted to the same $O(\Delta)$ centered envelope
used by \CPSMamba, but the transition remains the original right-endpoint
Mamba-3 transition. This method tests whether constraining the forcing gate
alone is sufficient.

\paragraph{Fixed midpoint.}
The endpoint weight is fixed to $w_n=\tfrac12$ for both the generator
interpolation and the forcing mixture. This removes data-dependent endpoint
selection while retaining the same second-order consistency structure as the
centered scheme.

\paragraph{\CPSMamba.}
The proposed method uses $A_n^{\mathrm{CPS}}=(1-w_n)A_{n-1}+w_n A_n$ with
the CPS gate \eqref{eq:cps_gate}. No additional recurrent state or second
selector is introduced.

\subsection{Mixed-Precision Implementation}
\label{app:lm_mixed_precision}

The final training runs use mixed precision in the model body while keeping
the consistency-critical recurrence calculations in FP32.

The quantities $\Delta_n$, $\kappa\Delta_n$, $\tanh(\kappa\Delta_n)$,
$w_n$, $A_n^{\mathrm{CPS}}$, and the resulting transition and trapezoidal
coefficients are evaluated in FP32 before the kernel boundary.

The remaining model computation uses the common mixed-precision execution
path.

The mathematical recurrence is unchanged by this implementation choice.

\subsection{Validation Protocol}
\label{app:lm_validation_protocol}

The primary metric is scheduled validation negative log-likelihood. The same
validation schedule is used for every method and seed.

The final reported value corresponds to the checkpoint after approximately
$100$M training tokens. Intermediate checkpoints are recorded at
approximately $10$M, $25$M, $50$M, $75$M, and $100$M tokens.

These checkpoints are used only to examine the training trajectory. Model
selection is not performed by choosing a favorable intermediate checkpoint.

\subsection{Per-Seed Results}
\label{app:lm_seed_results}

The final scheduled validation NLLs are:

\begin{table}[t]
    \centering
    \caption{
    Per-seed scheduled validation NLL after $100$M training tokens.
    Lower is better.
    }
    \label{tab:app_lm_seed_results}
    \begin{tabular}{lcccc}
        \toprule
        Method
        & Seed 17
        & Seed 29
        & Seed 43
        & Mean $\pm$ Std. \\
        \midrule
        Mamba-3
        & 4.37777
        & 4.36117
        & 4.36677
        & $4.36857 \pm 0.00662$ \\
        Envelope only
        & 4.38191
        & 4.37215
        & 4.36671
        & $4.37359 \pm 0.01126$ \\
        Fixed midpoint
        & 4.40023
        & 4.40493
        & 4.39268
        & $4.39928 \pm 0.00607$ \\
        \CPSMamba
        & 4.38075
        & 4.34996
        & 4.36667
        & $\mathbf{4.36580 \pm 0.01205}$ \\
        \bottomrule
    \end{tabular}
\end{table}

The paired differences \CPSMamba\ minus Mamba-3 are $0.00298$, $-0.01121$,
and $-0.00010$ (mean $-0.00278$). Because the direction is not identical
across all three seeds, we interpret this comparison as practical parity.
Against Fixed midpoint the paired differences are $-0.01947$, $-0.04017$,
and $-0.04082$ (mean $-0.03349$): \CPSMamba\ is lower in all three seeds.
Against Envelope only the paired differences are $-0.00115$, $-0.00642$,
and $-0.01581$ (mean $-0.00780$).

Mean final perplexities are approximately $81.39$ for Fixed midpoint and
$78.71$ for \CPSMamba, a relative reduction of about $3.3\%$. We do not
treat the much smaller mean perplexity difference versus Mamba-3 as evidence
of superiority, because the paired seed-level ordering is mixed.

\subsection{Intermediate Training Behavior}
\label{app:lm_intermediate_results}

The comparison between \CPSMamba\ and Fixed midpoint is already present at
the recorded $10$M--$100$M checkpoints: the mean \CPSMamba\ validation NLL
remains below Fixed midpoint throughout. The comparison with Mamba-3 remains
much closer, with the final ordering depending mildly on the random seed.

\subsection{Document-Level Paired Evaluation}
\label{app:lm_document_level}

As a supplementary diagnostic, we compute paired document-level NLL
differences on a fixed validation subset of $198$ documents. The paired
bootstrap intervals differ across seeds: seed 17 gives approximately
$0.00762$ with interval $[0.00372,\ 0.01156]$; seed 29 gives approximately
$-0.00117$ with interval $[-0.00582,\ 0.00303]$; seed 43 gives approximately
$-0.01010$ with interval $[-0.01480,\ -0.00565]$.

The three seeds therefore cover all three cases: one favors Mamba-3, one is
statistically indistinguishable under this diagnostic, and one favors
\CPSMamba. This is why the paper uses the language of practical parity rather
than claiming a statistically significant improvement over Mamba-3.

The document-level evaluation uses a fixed validation subset and is distinct
from the scheduled validation numbers reported in
Table~\ref{tab:app_lm_seed_results}.

\subsection{Gate Activity}
\label{app:lm_gate_diagnostics}

The consistency condition constrains the available endpoint range but does not
require the learned selector to remain near the midpoint at the finite
resolution used for language modeling.

A representative checkpoint from the final \CPSMamba\ runs has median
midpoint displacement approximately $0.1433$. The empirical fractions are
approximately $\Pr(|w_n-\tfrac12|>0.05)\approx 0.717$,
$\Pr(|w_n-\tfrac12|>0.10)\approx 0.629$, and
$\Pr(|w_n-\tfrac12|<0.01)\approx 0.105$.

These values show that the realized recurrence is not numerically equivalent
to a fixed midpoint rule.

Direct selector-gradient measurements from the final stable implementation
also remain nonzero. We restrict this statement to experiments in which the
selector gradient was explicitly recorded.

\subsection{Numerical Stability Audit}
\label{app:lm_stability_audit}

BF16 backward instability was observed in the selector-related path even when
the forward loss remained finite. Evaluating the consistency-critical path in
FP32 removed this failure. Final mixed-precision runs remained finite and
preserved nontrivial gate activity. These tests motivate the implementation
choice in Section~\ref{app:lm_mixed_precision} and are not used as evidence
for the main consistency theorem.

% ================================================================
% H. COMPUTATIONAL STRUCTURE AND IMPLEMENTATION DETAILS
% ================================================================

\section{Computational Structure and Implementation Details}
\label{app:computational_structure}

This appendix records the structural properties of \CPSMamba\ that are relevant
to efficient implementation. The purpose is not to claim identical wall-clock
performance to Mamba-3, which depends on kernel engineering, but to show that
the proposed discretization preserves the same temporal dependency pattern and
does not introduce an additional recurrent state or evaluation stage.

\subsection{Scalar Recurrence Form}
\label{app:scalar_recurrence}

For clarity, first consider a scalar state-space channel. The \CPSMamba\
recurrence is
\begin{equation}
    h_n
    =
    e^{\Delta_n A_n^{\mathrm{CPS}}}h_{n-1}
    +
    (1-w_n)\Delta_n
    e^{\Delta_n A_n^{\mathrm{CPS}}}f_{n-1}
    +
    w_n\Delta_n f_n,
    \label{eq:app_cps_scalar_full}
\end{equation}
where
\begin{equation}
    A_n^{\mathrm{CPS}}
    =
    (1-w_n)A_{n-1}
    +
    w_n A_n.
    \label{eq:app_cps_scalar_A}
\end{equation}

Define
\begin{equation}
    \alpha_n
    =
    e^{\Delta_n A_n^{\mathrm{CPS}}},
    \qquad
    \beta_n
    =
    (1-w_n)\Delta_n\alpha_n,
    \qquad
    \gamma_n
    =
    w_n\Delta_n.
    \label{eq:app_alpha_beta_gamma}
\end{equation}
Then
\begin{equation}
    \boxed{
    h_n
    =
    \alpha_n h_{n-1}
    +
    \beta_n f_{n-1}
    +
    \gamma_n f_n.
    }
    \label{eq:app_width_two_recurrence}
\end{equation}

Thus the state at time $n$ depends on one recurrent predecessor,
$h_{n-1}$, and two adjacent forcing values,
$f_{n-1}$ and $f_n$. This is the same temporal dependency width as the
exponential-trapezoidal Mamba-3 recurrence.

\subsection{Semiseparable Structure}
\label{app:semiseparable_structure}

Unrolling \eqref{eq:app_width_two_recurrence} yields the usual product of
transition factors times the two adjacent forcing contributions, the form
underlying scalar semiseparable recurrences \citep{dao2024mamba2}.
To make the structure explicit, collect the forcing sequence into a vector
\begin{equation}
    \bm f
    =
    \begin{bmatrix}
        f_0 &
        f_1 &
        \cdots &
        f_N
    \end{bmatrix}^{\top}.
\end{equation}
Ignoring the contribution from the initial state, the hidden-state sequence can
be written as
\begin{equation}
    \bm h
    =
    M\bm f,
    \label{eq:app_matrix_form}
\end{equation}
where $M$ is lower triangular.

For $j<n$, the contribution of $f_j$ to $h_n$ consists of at most two terms:
one arising as the right endpoint of step $j$ and one arising as the left
endpoint of step $j+1$. Their common dependence on future time is carried by
products of the form
\begin{equation}
    \prod_{k=j+1}^{n}\alpha_k.
    \label{eq:app_transition_product}
\end{equation}

Consequently, off-diagonal blocks retain the same low-rank factorization
pattern as the corresponding two-endpoint state-space recurrence. In the
scalar SISO setting, this remains a width-two semiseparable construction in
the temporal input representation.

The CPS modification therefore changes the local coefficients
\begin{equation}
    \alpha_n,
    \qquad
    \beta_n,
    \qquad
    \gamma_n,
\end{equation}
without changing the temporal rank pattern induced by the recurrence.

\subsection{Generator Interpolation Must Precede Exponentiation}
\label{app:generator_before_exponential}

A central implementation detail is that \CPSD\ interpolates the continuous
generators,
\begin{equation}
    A_n^{\mathrm{CPS}}
    =
    (1-w_n)A_{n-1}
    +
    w_nA_n,
\end{equation}
and only then forms
\begin{equation}
    \alpha_n
    =
    e^{\Delta_nA_n^{\mathrm{CPS}}}.
\end{equation}

This is not equivalent to interpolating discrete transitions:
\begin{equation}
    e^{\Delta_nA_n^{\mathrm{CPS}}}
    \neq
    (1-w_n)e^{\Delta_nA_{n-1}}
    +
    w_ne^{\Delta_nA_n}
\end{equation}
in general.

The distinction matters even in the scalar case and becomes more important for
matrix-valued generators. The consistency analysis in
Theorem~\ref{thm:full_leading_defect} relies specifically on the expansion of
the interpolated continuous generator before exponentiation.

Any implementation that instead interpolates already exponentiated transitions
corresponds to a different numerical scheme and is not covered by the theory
presented in this paper.

\subsection{Additional Operations}
\label{app:additional_operations}

Relative to the right-endpoint Mamba-3 recurrence, \CPSMamba\ adds the
construction
\begin{equation}
    A_n^{\mathrm{CPS}}
    =
    A_{n-1}
    +
    w_n
    \left(
        A_n-A_{n-1}
    \right)
    \label{eq:app_generator_increment_form}
\end{equation}
and the bounded gate
\begin{equation}
    w_n
    =
    \frac12
    +
    \frac12
    \tanh(\kappa\Delta_n)
    \tanh(u_n).
    \label{eq:app_gate_compute}
\end{equation}

For diagonal or elementwise state generators, both operations are elementwise.
The recurrence still requires one exponential evaluation for each transition
coefficient. It does not require an additional matrix exponential or an
additional forcing evaluation.

At the level of asymptotic sequence complexity, the additional arithmetic is
therefore constant per token and state channel. The sequential dependency depth
of the recurrence remains unchanged.

Step $n$ requires the adjacent generators $(A_{n-1},A_n)$, the same temporal
span already used by the two-endpoint forcing term. Interpolation is well
defined for general matrices and preserves diagonal or channelwise structure
whenever that family is closed under convex combination, so no dense matrix
exponential is introduced in those cases. Gate derivatives with respect to
$u_n$ and $\Delta_n$ are nonsingular for finite $\kappa$, $\Delta_n$, and
$u_n$; the language-model implementation nevertheless evaluates the
consistency-critical path in FP32, as documented in
Appendix~\ref{app:lm_details}.

\subsection{Asymptotic Comparison}
\label{app:asymptotic_comparison}

At the recurrence level, Table~3 summarizes the main structural comparison.

\begin{table}[t]
    \centering
    \caption{
    Structural comparison of the four discretizations used in the paper.
    The table concerns recurrence structure rather than measured wall-clock
    performance.
    }
    \label{tab:app_structural_comparison}
    \begin{tabular}{lcccc}
        \toprule
        Method
        & Two endpoints
        & Learned endpoint gate
        & Interpolated generator
        & Exponentials / step \\
        \midrule
        Mamba-3
        & Yes
        & Yes
        & No
        & 1 \\
        Envelope only
        & Yes
        & Yes
        & No
        & 1 \\
        Fixed midpoint
        & Yes
        & No
        & Yes
        & 1 \\
        \CPSMamba
        & Yes
        & Yes
        & Yes
        & 1 \\
        \bottomrule
    \end{tabular}
\end{table}

The comparison isolates the design change introduced by \CPSMamba. It retains
the two-endpoint selective recurrence, but applies the same endpoint weight to
the continuous generator before exponentiation.

\CPSMamba\ preserves one recurrent predecessor, two forcing endpoints, and one
transition exponential per step. Adjacent-generator interpolation and gate
evaluation add only elementwise work. The analysis does not establish identical
throughput or memory consumption relative to an optimized Mamba-3 kernel.
\end{document}